\documentclass[final,3p,times]{elsarticle}

\usepackage{subcaption}
\usepackage{amsmath}
\usepackage{hyperref}
\usepackage{amssymb}
\hypersetup{colorlinks,linkcolor={blue},citecolor={blue},urlcolor={red}} \usepackage{nicematrix} 
\usepackage{floatrow}
\usepackage{colortbl}
\usepackage{booktabs}  
\usepackage[export]{adjustbox}
\usepackage{cases}
\usepackage{verbatim}
\usepackage[title]{appendix}
\usepackage{tikz}
\usepackage[final]{pdfpages}
\usepackage{pdfpages}
\usepackage{diagbox}
\usepackage[integrals]{wasysym}
\usepackage{amsfonts} 
\usepackage{varioref} 
\usepackage{float}
\usepackage{placeins}
\usepackage{epsfig}
\usepackage{epstopdf}
\usetikzlibrary{shadings}
\usetikzlibrary{arrows}
\usetikzlibrary{shapes}
\usetikzlibrary{decorations}
\usepackage{bm}
\usepackage{mathtools}
\usepackage{graphicx}
\usepackage{caption}
\usepackage{tabularx}
\renewcommand{\arraystretch}{1.5}
\usepackage{graphicx}
\usepackage{subcaption}
\usepackage{booktabs}
\usepackage{multirow}

\usepackage{breqn}
\usepackage{array}
\usepackage{stmaryrd}
\usepackage{amsmath}
\usepackage{mathtools}

\DeclarePairedDelimiter\abs{\lvert}{\rvert}%
\DeclarePairedDelimiter\norm{\lVert}{\rVert}%

\makeatletter
\let\oldabs\abs
\def\abs{\@ifstar{\oldabs}{\oldabs*}}
\let\oldnorm\norm
\def\norm{\@ifstar{\oldnorm}{\oldnorm*}}
\makeatother
\usepackage{algorithm}
\usepackage{algpseudocode}
\usepackage{lipsum,graphicx}
 \usepackage{lineno}

\usepackage{rotating}
\usepackage{makecell}

\begin{document}

\makeatletter
\renewcommand{\thefnote}{\ensuremath{\dagger}}
\makeatother

\begin{frontmatter}
\title{Space--Time Treatment of Shock Errors in Physics-Informed Neural Networks for Dam-Break Flows with Artificial Viscosity and Block Gauss--Seidel Sweeping}

\author[ets,enseirb]{Mehdi Yahiaoui\fnref{eqcontrib}}
\author[ets]{Mathieu Mullins\fnref{eqcontrib}}
\author[ets]{Azzeddine Soulaïmani\corref{cor1}}

\address[ets]{École de technologie supérieure, Montréal, Canada}
\address[enseirb]{ENSEIRB-MATMECA, Bordeaux INP, France}

\fntext[eqcontrib]{These authors contributed equally to this work.}
\cortext[cor1]{Corresponding author. Email address: azzeddine.soulaimani@etsmtl.ca}

\begin{abstract}

Physics-informed neural networks (PINNs) solve partial differential equations without a mesh, but their smooth approximations struggle with the sharp gradients and discontinuities of hyperbolic conservation laws. This study examines that difficulty on the shallow-water equations, using the one-dimensional flow-over-a-hump, the one-dimensional Stoker's dam break, and the two-dimensional radial dam break. The non-conservative and fully conservative formulations are compared in terms of field accuracy, mass conservation, and training stability. Three training strategies are proposed: a novel block Gauss--Seidel sweeping iteration over sequence-to-sequence time windows, which reduces the error accumulated across windows; and two adaptations of artificial viscosity to the shallow-water residual, a vanishing-viscosity curriculum and a compression-switched shock-capturing viscosity. In full double precision, the conservative form trains stably and gives the lowest mass-conservation error of the study (0.0077\%). On the flow-over-a-hump, combining the curriculum with block Gauss--Seidel sweeping reduces the velocity error from 6.37\% to 2.68\% relative to a mono-domain baseline. On the dam break, the error remains concentrated at the shock across hyperparameters. However, pairing the conservative formulation with the shock-capturing viscosity is effective: it reduces the velocity error from 8.33\% to 3.09\% at matched depth and is the only pairing free of instability on the swept formulation--viscosity type grid. With a shock-thickness continuation during training, the same pairing reaches a depth error of 1.58\% on the radial dam break, measured against a finite-volume reference. This article improves on one of the main limitations of PINNs in shock-dominated problems: the concentration of errors at the shock front.

\end{abstract}


\end{frontmatter}

\section{Introduction}
\label{intro}

The shallow-water equations (SWEs) \cite{saint-venant_theorie_1871} remain a fundamental model for free-surface flows and are widely employed for flood modelling and dam-break analysis. As a system of nonlinear hyperbolic conservation laws, the SWEs admit solutions featuring sharp gradients and shock discontinuities. Finite volume methods equipped with Riemann solvers, flux limiting strategies, and shock-capturing mechanisms resolve such solutions robustly \cite{audusse_fast_2004,bradford_finite-volume_2002,brufau_zero_2004,loukili_numerical_2007,zokagoa_modeling_2010,delmas_multi-gpu_2022}: they enforce conservation at the discrete level and are specifically designed to handle discontinuities. Their computational cost, however, may become significant in multi-query settings such as optimization, uncertainty quantification or real-time flood forecasting.

Physics-informed neural networks (PINNs) \cite{raissi_physics-informed_2019} are a mesh-free framework for solving partial differential equations (PDEs) that embeds the governing equations directly into the loss function. PINNs approximate the solution as a smooth, continuous function, and they enforce the PDEs, boundary, and initial conditions through residual minimization at collocation points. Once trained, the resulting surrogate can be rapidly evaluated at arbitrary space--time locations, which is attractive for parametric studies.

However, the application of PINNs to hyperbolic conservation laws raises fundamental computational challenges. Hyperbolic PDEs, including the SWEs, develop sharp gradients and discontinuities that are not naturally aligned with the smooth functional priors of standard neural networks. In contrast to classical finite-volume schemes, which are explicitly constructed to capture shocks through upwinding and flux-based discretizations, PINNs rely on global smooth approximations whose ability to represent discontinuous solutions remains limited \cite{fuks_limitations_2020}. PINNs also exhibit well-documented optimization difficulties, including spectral bias \cite{rahaman_spectral_2019,wang_eigenvector_2021}, gradient imbalance \cite{wang_understanding_2021,wang_when_2022}, and violations of temporal causality \cite{wang_respecting_2022}. These difficulties are most pronounced in strongly nonlinear, discontinuity-dominated flows.

Several strategies target the shock directly. Fuks and Tchelepi \cite{fuks_limitations_2020} showed that adding a second-order diffusion term to the residual allows PINNs to recover the position and amplitude of shocks, at the cost of a manually tuned viscosity. Coutinho et al.~\cite{coutinho_physics-informed_2023} removed this tuning by learning the artificial viscosity during training, either as a global value or as a map localized around the shocks. Wassing et al.~\cite{wassing_physics-informed_2025} reduced the viscosity during training and localized it with an analytical shock sensor, which enabled PINN solutions of transonic Euler flows around an airfoil. Liu et al.~\cite{liu_discontinuity_2023} used the velocity divergence to detect compression and down-weight the residual near shocks. Other approaches modify the formulation itself, through conservative domain decomposition \cite{jagtap_conservative_2020} or weak and variational residuals \cite{kharazmi_hp-vpinns_2021}. In the artificial-viscosity approaches, the dissipation is either uniform, learned, or switched on by a sensor; to the authors' knowledge, the compression switch of von Neumann and Richtmyer \cite{vonneumann_method_1950}, in which the viscosity scales with the local velocity divergence, has not been used to regularize a PINN residual, nor have these methods been assessed on the SWEs.

Several studies have explored the application of PINNs to the SWEs. Leiteritz et al.~\cite{leiteritz_learning_2021} investigated different activation functions and compared conservative and non-conservative SWE formulations, reporting improved stability for the latter. Dazzi \cite{dazzi_physics-informed_2024} proposed a dry--wet interface strategy for SWEs with topography. Yin et al.~\cite{yin_physics-informed_2025} demonstrated the feasibility of applying PINNs to SWE problems, albeit with substantial computational overhead. Other efforts include approaches tailored to improved handling of sharp gradients \cite{zhan_solving_2025}, alternative coordinate formulations \cite{zhou_modeling_2025}, coupled level-set approaches \cite{mullins_physics-informed_2025}, and hybrid primitive--conservative representations \cite{tian_physics-informed_2025}. Additional work has applied PINNs to real flood scenarios \cite{qi_physics-informed_2024}.

Various general-purpose techniques improve PINN training: architectural modifications such as modified multilayer perceptrons (MMLPs) \cite{wang_understanding_2021}, PirateNet \cite{wang_piratenets_2025}, and Fourier feature embeddings \cite{rahaman_spectral_2019,tancik_fourier_2020}; and algorithmic strategies such as random weight factorization (RWF) \cite{wang_random_2022}, causal training \cite{wang_respecting_2022}, gradient-norm loss balancing \cite{chen_gradnorm_2018}, adaptive activation functions \cite{jagtap_adaptive_2020}, and sequence-to-sequence (S2S) training \cite{krishnapriyan_characterizing_2021} together with its causal sweeping variants over temporal decompositions \cite{penwarden_unified_2023}. A previous systematic benchmarking of these enhancements on hyperbolic SWEs \cite{mullins_benchmarking_2026} showed that together they bring PINNs to an accurate global approximation, but that the error concentrates at the shock and accumulates from one sequence-to-sequence time window to the next. No single enhancement resolves the steep fronts and discontinuities typical of dam-break flows.

The objective of the present study is therefore to reduce this shock-localized error within the strong-form PINN framework, by acting on the formulation of the governing equations, on the chain of time windows, and on the regularization at the shock. Three benchmark problems are considered: the one-dimensional flow over a hump \cite{leiteritz_learning_2021, mullins_physics-informed_2025-1}, the one-dimensional dam break on a wet bed (the Stoker problem) \cite{delestre_swashes_2013} and the two-dimensional radial dam break \cite{alcrudo_high-resolution_1993}. The principal contributions of this study are as follows:

\begin{enumerate}
    \item A block Gauss--Seidel sweeping (BGSS) iteration, new to PINNs, that wraps the sequence-to-sequence window chain in an outer relaxation: each window is retrained from its own checkpoint of the previous sweep, so that the error accumulated across window junctions is reduced. Two implementation requirements are identified: a re-sweep schedule with a constant learning rate and no warm-up, and frozen loss weights during the L-BFGS phase.

    \item Two adaptations of artificial viscosity to the SWE residual: a vanishing-viscosity curriculum with a prescribed log-linear schedule and a per-window floor for sequence-to-sequence training; and the shock-capturing viscosity using a von Neumann--Richtmyer compression viscosity switch, depth-weighted for the conservative formulation and extended to two dimensions through the velocity divergence with a shock-thickness continuation during training.

    \item A comparison of the non-conservative and fully conservative formulations. The conservative form, reported as less stable \cite{leiteritz_learning_2021}, trains stably in full double precision when the depth division is confined to the flux, and gives the lowest mass-conservation error of the study ($0.0077\%$).

    \item A quantitative assessment of the three benchmarks. On the flow over a hump, combining the curriculum with BGSS reduces the relative velocity error from $6.37\%$ to $2.68\%$ relative to a mono-domain baseline. On the dam break, the error remains concentrated at the shock across all tested network depths, collocation densities, formulations, and viscosity types; pairing the conservative formulation with the shock-capturing viscosity reduces the velocity error from $8.33\%$ to $3.09\%$ at matched depth ($2.14\%$ at best), and is the only pairing free of instability across the swept formulation--viscosity type grid. On the radial dam break, the same pairing reaches a depth error of $1.58\%$ against a fine axisymmetric finite-volume reference.
\end{enumerate}

The remainder of this paper is organized as follows. Section~\ref{sec:swe} reviews the shallow-water equations and their alternative formulations. Section~\ref{sec:methods} presents the PINN framework and the training strategies used. Section~\ref{sec:results} reports the numerical results for the benchmark problems, with emphasis on shock resolution, wave propagation, and mass conservation. Concluding remarks are given in Section~\ref{sec:conclusion}, where the implications of these findings for hyperbolic CFD applications are discussed.

\section{The shallow-water equations}
\label{sec:swe}
The shallow-water equations (SWEs), also known as the Saint–Venant equations, are a depth-averaged approximation of the Navier–Stokes equations used for modelling free-surface flows such as rivers, lakes, coastal domains, and certain oceanic processes. Like the Navier–Stokes equations, the SWEs enforce conservation of mass and momentum, but rely on the assumptions of a shallow water column, hydrostatic pressure, incompressibility, and horizontally depth-averaged velocities.

Under these assumptions, the SWEs govern the evolution of the water depth $h(x,y,t)$ and the depth-averaged velocity components $u(x,y,t)$ and $v(x,y,t)$. Several mathematically equivalent formulations may be derived depending on how the governing equations are expressed. In this work, we focus on three commonly used forms: the conservative formulation, the non-conservative (primitive) formulation, and a hybrid primitive–conservative formulation.

The conservative form expresses the equations in terms of the conserved variables $h$ and the momentum components $hu$ and $hv$. This representation aligns naturally with traditional numerical methods such as finite volume and finite difference schemes, as it explicitly enforces global conservation properties and facilitates the treatment of discontinuities through flux-based methods.

An alternative is the non-conservative (primitive) form, in which the PDEs are expressed directly using the variables $(h, u, v)$. Although mathematically equivalent to the conservative form for smooth solutions, the primitive formulation avoids the division of momentum by depth, which is required to recover velocities. This is particularly relevant in the context of PINNs, where near-dry states $(h \approx 0)$   may introduce numerical instabilities, ill-conditioned gradients, or large error amplification in nonlinear terms.  As demonstrated by Leiteritz et al.~\cite{leiteritz_learning_2021}, the primitive form generally improves PINN training stability by preventing division-by-zero issues and mitigating the strong gradient nonlinearities that arise when evaluating terms such as $\partial_x(hu^2)$.

To combine the conservative formulation's conservation properties with the improved numerical stability of the primitive formulation, a primitive–conservative formulation has been introduced. This approach rewrites the conservative equations fully in terms of primitive variables while maintaining a structure consistent with the underlying flux-conservation laws~\cite{tian_physics-informed_2025}. As a result, it retains desirable conservation behaviour while improving conditioning for gradient-based learning methods such as PINNs.

\subsection{Dimensionless non-conservative SWE}
Only the full dimensionless form of the non-conservative SWEs is presented to keep the manuscript concise. Nondimensionalization is standard practice in computational fluid dynamics, as it removes dependence on physical units and makes the governing equations applicable across a broad range of scales. It also improves the numerical stability of PINN training by rescaling all variables to comparable magnitudes, analogous to standard normalization techniques used in neural networks.

\begin{figure}[H]
    \centering
    \includegraphics[width=0.6\linewidth]{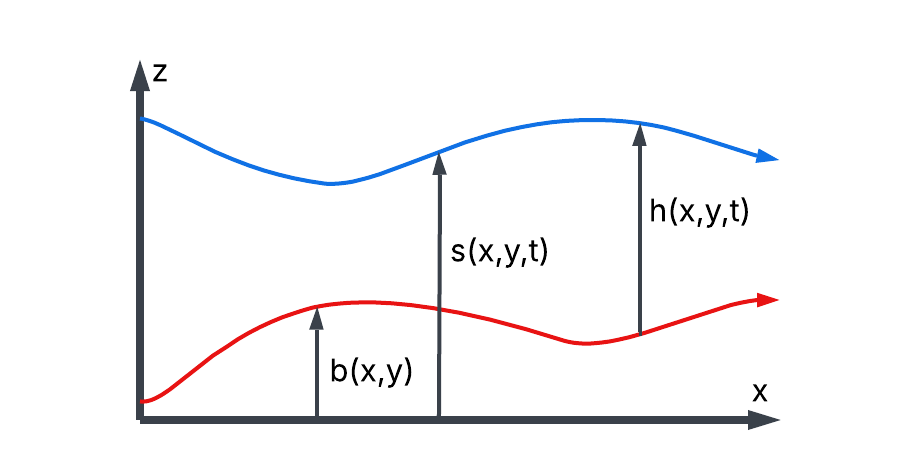}
    \caption{Notation for the Shallow-Water Equations}
    \label{fig:swe_notation}
\end{figure}

To nondimensionalize the non-conservative SWEs, we introduce the characteristic velocity
 $U^*$, length $L^*$, and water depth $H^*$, together with the associated time scale $T^* = L^*/U^*$. The dimensionless spatial and temporal coordinates are defined as
\[
x^* = \frac{x}{L^*}, \qquad y^* = \frac{y}{L^*}, \qquad t^* = \frac{t}{T^*},
\]
and the corresponding dimensionless flow variables are given by
\[
u^* = \frac{u}{U^*}, \qquad v^* = \frac{v}{U^*}, \qquad h^* = \frac{h}{H^*}, \qquad b^* = \frac{b}{H^*},
\]
where $b(x,y)$ denotes the bathymetry. The Froude number is defined as
\[
\mathrm{Fr} = \frac{U^*}{\sqrt{g H^*}},
\]
which characterizes the ratio between inertial and gravitational forces.
A graphical representation of the notation is shown in Figure \ref{fig:swe_notation}.

Under these definitions, the dimensionless SWEs in non-conservative form can be written as follows.

\textit{Continuity equation:}
\begin{equation}
\frac{\partial h^*}{\partial t^*}
+ u^* \frac{\partial h^*}{\partial x^*}
+ v^* \frac{\partial h^*}{\partial y^*}
+ h^* \left( \frac{\partial u^*}{\partial x^*} + \frac{\partial v^*}{\partial y^*} \right)
= 0.
\label{eq:swe_nc_cont_adim}
\end{equation}

\textit{Momentum equation in the $x$-direction:}
\begin{equation}
\frac{\partial u^*}{\partial t^*}
+ u^* \frac{\partial u^*}{\partial x^*}
+ v^* \frac{\partial u^*}{\partial y^*}
+ \frac{1}{\mathrm{Fr}^2} \frac{\partial h^*}{\partial x^*}
= -\frac{1}{\mathrm{Fr}^2} \frac{\partial b^*}{\partial x^*},
\label{eq:swe_nc_x_mom_adim}
\end{equation}

\textit{Momentum equation in the $y$-direction:}
\begin{equation}
\frac{\partial v^*}{\partial t^*}
+ u^* \frac{\partial v^*}{\partial x^*}
+ v^* \frac{\partial v^*}{\partial y^*}
+ \frac{1}{\mathrm{Fr}^2} \frac{\partial h^*}{\partial y^*}
= -\frac{1}{\mathrm{Fr}^2} \frac{\partial b^*}{\partial y^*}.
\label{eq:swe_nc_y_mom_adim}
\end{equation}
Friction is ignored in all the problems considered in the present study. A detailed derivation of the nondimensional non-conservative SWEs is available in~\cite{mullins_reseaux_2025}.

\subsection{Dimensionless conservative SWE}
\label{ssec:swe_cons_adim}

Because the fully conservative formulation is revisited in Sections~\ref{sssec:conservative_hump} and~\ref{sssec:1ddam_plateau}, it is stated here in one dimension only. Let $\mathbf{U} = (h^*,\, h^*u^*)^\top$ denote the vector of conserved variables. Neglecting friction, the dimensionless system reads
\begin{equation}
\frac{\partial \mathbf{U}}{\partial t^*}
+ \frac{\partial \mathbf{F}(\mathbf{U})}{\partial x^*}
= \mathbf{S}(\mathbf{U}),
\qquad
\mathbf{F}(\mathbf{U}) =
\begin{pmatrix}
h^*u^* \\[4pt]
h^*u^{*2} + \dfrac{h^{*2}}{2\,\mathrm{Fr}^2}
\end{pmatrix},
\qquad
\mathbf{S}(\mathbf{U}) =
\begin{pmatrix}
0 \\[4pt]
-\dfrac{h^*}{\mathrm{Fr}^2}\,\dfrac{\partial b^*}{\partial x^*}
\end{pmatrix}.
\label{eq:swe_cons_adim}
\end{equation}
Two features distinguish this form from \eqref{eq:swe_nc_cont_adim}--\eqref{eq:swe_nc_x_mom_adim}: the hydrostatic pressure is carried inside the flux instead of appearing as a separate gradient term, and the bathymetry source acquires a factor $h^*$. When a network outputs $\mathbf{U}$ directly, the velocity becomes a derived quantity $u^* = (h^*u^*)/h^*$. This reintroduces a division by the depth value, the very pitfall that motivates the preference for the primitive form, but the division is confined to the flux evaluation and to the a posteriori reconstruction of $u^*$, and never enters the initial or boundary conditions.

Throughout the results, we also report the free-surface elevation
\begin{equation}
s^*(x^*,t^*) = h^*(x^*,t^*) + b^*(x^*),
\label{eq:free_surface}
\end{equation}
which is the natural field to display when the bathymetry is non-trivial, and which appears in the spatio-temporal maps of Sections~\ref{sssec:sweep} and~\ref{sssec:1ddam_refinement}.

For simplicity of notation, we omit the asterisk denoting dimensionless variables in the sections that follow; every field and coordinate is understood to be dimensionless, while $U^*$, $L^*$ and $H^*$ keep their asterisks as characteristic scales.

\section{Methods}
\label{sec:methods}
In the following subsections, we present the PINN framework, the baseline enhancements our solver builds on, and the training strategies that this work introduces or studies.

\subsection{Physics-informed neural networks (PINNs)}
\label{ssec:pinn}
We consider a general system of partial differential equations of the form
\begin{equation}
\bm{q}_t(\bm{x}, t) + \mathcal{N}[\bm{q}](\bm{x}, t) = 0,
\qquad t \in (0, T], \ \bm{x} \in \Omega,
\label{eq:general_pde}
\end{equation}
where $\bm{q}$ denotes the unknown solution field, $\mathcal{N}[\cdot]$ is a differential operator, $t$ is the temporal coordinate, and $\bm{x}$ represents the spatial coordinates. The notation $\bm{q}_t$ denotes the partial derivative of $\bm{q}$ with respect to time. The $D$-dimensional spatial domain is denoted by $\Omega \subset \mathbb{R}^{D}$, and $T$ is the final simulation time.

Equation~\eqref{eq:general_pde} is supplemented with an initial condition and suitable boundary conditions,
\begin{equation}
\bm{q}(\bm{x},0) = \bm{g(x)}, \qquad \bm{x} \in \Omega,
\label{eq:ic_pde}
\end{equation}
\begin{equation}
\mathcal{B}[\bm{q}] = 0,
\qquad t \in (0, T], \quad \bm{x} \in \partial\Omega,
\label{eq:bc_pde}
\end{equation}
where $g$ specifies the initial state and $\mathcal{B}[\cdot]$ denotes a boundary operator, such as the Dirichlet, Neumann, Robin, or periodic boundary conditions.

Within the PINN framework, the solution of~\eqref{eq:general_pde} is approximated by a deep neural network $\bm{q}_\theta(t,\bm{x})$, parameterized by $\theta$. These parameters are learned by minimizing a composite loss function that penalizes violations of the initial condition, boundary conditions, and governing equations:
\begin{equation}
\mathcal{L}(\theta)
= \lambda_{ic} \mathcal{L}_{ic}(\theta)+
\lambda_{bc} \mathcal{L}_{bc}(\theta)+
\lambda_{r} \mathcal{L}_{r}(\theta),
\label{eq:loss_function}
\end{equation}
where the weighting coefficients $\lambda_{ic}$, $\lambda_{bc}$, and $\lambda_r$ determine the relative importance of each constraint during training.
The initial condition, boundary condition and residual losses are respectively defined by equations \eqref{eq:loss_ic}, \eqref{eq:loss_bc} and \eqref{eq:loss_res}, where the PDE residual $\mathcal{R}_\theta$ is defined by equation \eqref{eq:residual}.

\begin{equation}
\mathcal{L}_{ic}(\theta) = \frac{1}{N_{ic}} \sum_{i=1}^{N_{ic}} \left|\bm{q}_\theta(x_{ic}^i,0) - g(x_{ic}^i)\right|^2,
\label{eq:loss_ic}
\end{equation}
\begin{equation}
\mathcal{L}_{bc}(\theta) = \frac{1}{N_{bc}} \sum_{i=1}^{N_{bc}} \left|\mathcal{B}[\bm{q}_\theta](x_{bc}^i, t_{bc}^i)\right|^2.
\label{eq:loss_bc}
\end{equation}
\begin{equation}
\mathcal{L}_r(\theta) = \frac{1}{N_r} \sum_{i=1}^{N_r} \left|\mathcal{R}_\theta(x_r^i, t_r^i)\right|^2,
\label{eq:loss_res}
\end{equation}
\begin{equation}
\mathcal{R}_\theta(x,t) 
= \frac{\partial \bm{q}_\theta}{\partial t}(x,t)
+ \mathcal{N}[\bm{q}_\theta](x,t).
\label{eq:residual}
\end{equation}

The sets of collocation points ${\{x_{ic}^i}\}_{i=1}^{N_{ic}}$, ${\{x_{bc}^i,t_{bc}^i\}}_{i=1}^{N_{bc}}$, and ${\{x_r^i,t_r^i\}}_{i=1}^{N_r}$ are sampled within the computational domain, using a given probability density function (e.g., uniform), to evaluate the initial condition, boundary condition, and residual losses, respectively.

All derivatives in the residual~\eqref{eq:residual} are evaluated pointwise by automatic differentiation, so the governing equations are differentiated exactly, without the discretization error of a mesh-based scheme; the initial and boundary conditions are then enforced by minimizing the composite loss~\eqref{eq:loss_function}.

\subsection{Baseline architecture and training enhancements}
\label{ssec:baseline}
Our PINNs build on a set of established enhancements that we adopt without modification and summarize here, referring to the original works for details. Random weight factorization (RWF) reparameterizes each weight as a scalar magnitude times a unit direction to reshape the loss landscape \cite{wang_random_2022}. Random Fourier features map the inputs through sinusoids of Gaussian-sampled frequencies to mitigate spectral bias \cite{rahaman_spectral_2019,tancik_fourier_2020}. The modified MLP (MMLP) enriches each layer with a gated blend of two input encodings \cite{wang_understanding_2021}. PirateNet stacks gated residual blocks with adaptive skip connections initialized to the identity, so that the network deepens only as needed and reduces to a linear model at initialization; this last property enables a physics-informed initialization (PI-init) that fits the final layer to the initial condition by the least squares method \cite{wang_piratenets_2025}. Causal training weights the residual so that later times are learned only after earlier ones have been resolved \cite{wang_respecting_2022}, and gradient-norm balancing (GradNorm) rescales the loss terms to equalize their gradient magnitudes \cite{chen_gradnorm_2018,wang_experts_2023}. Unless stated otherwise, these enhancements are all active: PirateNet is the backbone and PI-init is applied on the first time window.

\subsection{Training strategies for shock-dominated flows}

This section presents the training strategies evaluated on the shock-dominated benchmarks: sequence-to-sequence training (S2S) \cite{krishnapriyan_characterizing_2021}, block Gauss--Seidel sweeping (BGSS), numerical diffusion \cite{fuks_limitations_2020}, a vanishing-viscosity curriculum, a shock-capturing viscosity, and a final quasi-Newton refinement phase \cite{liu_limited_1989}. BGSS for S2S in PINNs, the vanishing-viscosity curriculum for SWE, and the shock-capturing viscosity for SWE are introduced in the present work; the others are described here because they interact directly with them.

\subsubsection{Sequence-to-sequence training}
\label{sssec:seq2seq}
Standard PINNs are typically trained over the full space–time domain, implicitly assuming that the solution can be learned globally in a single optimization process. For time-dependent problems with strong temporal dependencies, this global formulation may be suboptimal, as prediction errors at early times can propagate and degrade solution quality at later stages.

Sequence-to-sequence (S2S) training \cite{krishnapriyan_characterizing_2021} addresses this limitation by decomposing the temporal domain $[0,T]$ into $N_w$ smaller time windows $I_i = [t_i, t_{i+1}]$, with $t_i = i\,\Delta T$ and $\Delta T = T/N_w$. A PINN is trained sequentially on each subdomain $\Omega \times I_i$. The exact initial condition is used only on the first interval; for $i \ge 1$, the initial condition at $t_i$ is the state predicted at the end of window $i-1$. We refer to this transfer as a \emph{hard restart}: the state is passed across the junction, but the network parameters and the optimizer state are re-initialized, so that each window is a fresh optimization problem. The hard restart is what makes each window easy to optimize, and it is also what makes the scheme accumulate error: any inaccuracy in the predicted state at $t_i$ is inherited exactly by window $i$ and cannot be corrected downstream. Section~\ref{sssec:sweep_method} introduces an outer iteration designed to attack this accumulation.

By enforcing a sequential propagation of the solution in time, the S2S strategy improves stability and accuracy for stiff and highly transient PDEs, including higher-order models and high-speed transport problems \cite{mattey_novel_2022, penwarden_unified_2023}.

\subsubsection{Block Gauss--Seidel sweeping}
\label{sssec:sweep_method}

Sequence-to-sequence training propagates the solution forward through a chain of time windows via hard restarts, but the error accumulates from one window to the next, the later windows carrying most of the residual. Block Gauss--Seidel sweeping (BGSS) augments S2S by wrapping the window chain in an outer block Gauss--Seidel iteration, in the spirit of waveform-relaxation methods for evolution problems \cite{gander_optimized_2007}. Treating each time window as a block of unknowns, the initial pass (sweep~$0$) reproduces the standard S2S chain with the full training budget. Each subsequent re-sweep $m \ge 1$ then revisits the windows in order: the parameters of window $k$ are reloaded from the checkpoint of the \emph{same} window $k$ obtained at sweep $m-1$, rather than chained from the current window $k-1$. This same-window reload across sweeps is the BGSS signature. The initial condition restarts from the true physical state at the beginning of each sweep and is propagated forward within the sweep. Each late window therefore benefits from both a refined upstream state and additional refinement passes.

The re-sweeps operate on a reduced iteration budget, since they restart from nearly converged blocks and only need to refine. Let $S$ be the number of Adam steps of the full pass. A single hyperparameter, the \emph{budget divisor} $d \ge 1$, sets the re-sweep budget to $S/d$ steps per window, so that $d = 10$ denotes a light re-sweep and $d = 2$ an aggressive one. The influence of $d$ is quantified in Section~\ref{sssec:curriculum}.

Two implementation points must be addressed.

\paragraph{Optimizer schedule at re-entry} A re-sweep restores the network parameters but resets the Adam optimizer state and step counter. Reusing the original learning-rate schedule triggers a new warm-up phase, applying a high learning rate to an already converged network. This destroys the solution: we observed the relative velocity error spike to 340\% exactly at the warm-up peak. To prevent this, re-sweeps require a dedicated schedule using a strictly constant, low learning rate with zero warm-up. This problem is not unique to our scheme; it is a generic pitfall of wrapping outer iterations around PINN optimizers.

\paragraph{Frozen loss weights under L-BFGS} To preserve the stability of the quasi-Newton refinement (Section~\ref{sssec:lbfgs}), the adaptive loss weights are frozen during the L-BFGS phase of the re-sweeps. Updating them would make the objective non-stationary between successive iterations, so that the accumulated curvature pairs would no longer correspond to a single function, violating the secant condition on which L-BFGS relies.

As shown in Section~\ref{sssec:sweep}, the convergence of the sweeping iteration is generally non-monotone, so the optimal sweep must be selected rather than the final one. The procedure is summarized in Algorithm~\ref{alg:sweep}.

\begin{algorithm}[H]
\caption{Proposed block Gauss--Seidel sweeping over S2S time windows}
\label{alg:sweep}
\begin{algorithmic}[1]
\State \textbf{Input:} number of windows $N_w$, number of re-sweeps $M$, full budget $S$, budget divisor $d$
\State \textbf{Sweep 0 (standard S2S chain, full budget):}
\For{$k = 1$ to $N_w$}
  \State Set the initial condition to the exact state if $k=1$, else to the prediction of window $k-1$ at $t_k$;
  \State Train window $k$ for $S$ Adam steps and store the checkpoint $\theta_k^{(0)}$;
\EndFor
\For{$m = 1$ to $M$}
  \For{$k = 1$ to $N_w$}
    \State Set the initial condition to the exact state if $k=1$, else to the prediction of window $k-1$ at sweep $m$;
    \State Initialize the parameters from $\theta_k^{(m-1)}$, i.e. the same window at the previous sweep;
    \State Train for $S/d$ steps using the re-sweep schedule (no warm-up, reduced learning rate);
    \State Freeze the adaptive loss weights during the L-BFGS phase, if enabled;
    \State Store the checkpoint $\theta_k^{(m)}$;
  \EndFor
  \State Evaluate the global error of sweep $m$ on the complete space--time field;
\EndFor
\State Return the sweep minimizing the global error, the convergence being non-monotone.
\end{algorithmic}
\end{algorithm}

\subsubsection{Numerical diffusion}
SWEs contain nonlinear terms that are responsible for the formation of discontinuities, such as shocks. These strong spatial variations can pose significant challenges when training PINNs and often lead to numerical instability or poor convergence. A well-established approach in the analysis of hyperbolic PDEs is the artificial viscosity method, used to obtain physically admissible weak solutions \cite{lax_hyperbolic_2006}. This method relies on the fact that the entropy solutions of inviscid equations, including those containing shocks, can be interpreted as limits of solutions to viscous equations as the viscosity coefficient tends to zero.
Inspired by this principle, Fuks and Tchelepi \cite{fuks_limitations_2020} proposed adding a second-order diffusion term to a nonlinear two-phase transport problem in porous media. This modification renders the PDE parabolic, producing smooth, shock-free solutions that are significantly easier for PINNs to approximate. With the added diffusion, the authors demonstrated that PINNs could accurately recover both the position and amplitude of shocks in their transport problem using this simple adjustment to the PDE residual. Coutinho et al.~\cite{coutinho_physics-informed_2023} later removed the need to prescribe the viscosity by learning it during training, either as a global value or as a map localized around the shocks.

Following the same idea, a second-order numerical diffusion term, $\nu (u_{xx} + u_{yy})$, can be added to the momentum equations of the SWEs. The continuity equation is left unchanged, so the regularized system is mixed hyperbolic--parabolic rather than fully parabolic. As a result, the nondimensional $x$-momentum equation~\eqref{eq:swe_nc_x_mom_adim}, written in the non-conservative form, becomes
\begin{equation}
\frac{\partial u}{\partial t}
+ u \frac{\partial u}{\partial x}
+ v \frac{\partial u}{\partial y}
+ \frac{1}{\text{Fr}^{2}} \frac{\partial h}{\partial x}
= -\frac{1}{\text{Fr}^{2}} \frac{\partial b}{\partial x}
+ \nu \left(
\frac{\partial^2 u}{\partial x^{2}}
+ \frac{\partial^2 u}{\partial y^{2}}
\right),
\label{eq:swe_nc_x_mom_adim_diff}
\end{equation}
where the coefficient $\nu$ represents the numerical viscosity; an analogous term is added to the $y$-momentum equation. The choice of $\nu$ is critical: values that are too small make the diffusion ineffective, while too large values over-smooth the solution and may degrade accuracy. Because the optimal $\nu$ is highly problem-dependent, there is no universal guideline, and an appropriate value must be identified empirically. In the present study, $\nu$ is tuned in this way whenever a fixed viscosity is used.

\subsubsection{Vanishing-viscosity curriculum}
\label{sssec:curriculum_method}

The numerical diffusion described above regularizes the residual with a \emph{fixed} viscosity $\nu$, whose optimal value is problem-dependent. The vanishing-viscosity curriculum avoids the issue of finding the optimal $\nu$ by annealing it during training rather than fixing it. It is motivated by the vanishing-viscosity limit, in which the viscous solution converges to the entropy solution of the hyperbolic problem as $\nu \to 0$ \cite{lax_hyperbolic_2006}. This convergence is established for scalar conservation laws and, under restrictive assumptions, for systems; for the momentum-only regularization of Eq.~\eqref{eq:swe_nc_x_mom_adim_diff} it serves as a motivation rather than a guarantee. For $\nu > 0$ the shock is replaced by a steep but continuous layer, which a smooth $C^\infty$ network can approximate.

Progressively hardening the problem during training has been used before in PINNs: Krishnapriyan et al.~\cite{krishnapriyan_characterizing_2021} increase a PDE coefficient over the course of training (curriculum regularization), and Coutinho et al.~\cite{coutinho_physics-informed_2023} let the network learn the artificial viscosity instead of fixing it a priori. The curriculum used here prescribes the viscosity schedule explicitly and adapts it to sequence-to-sequence training through a per-window floor.

The coefficient is annealed log-linearly from a high $\nu_{\text{start}}$ (wide, easily learned front) toward a low $\nu_{\text{end}}$ (sharp front, close to the inviscid reference):
\begin{equation}
\log \nu(k) = (1-p)\,\log \nu_{\text{start}} + p\,\log \nu_{\text{end}},
\qquad p = \min\!\left(\frac{k}{(1-\rho)\,K},\, 1\right),
\label{eq:visc_schedule}
\end{equation}
where $k$ is the current Adam step, $K$ the total number of the window's Adam steps, and $\rho$ a hold fraction during which $\nu$ is kept at $\nu_{\text{end}}$ before the quasi-Newton phase, allowing the network to settle in the sharp regime. Because $\nu$ spans several orders of magnitude, the interpolation is performed in logarithmic space. Throughout this study we use $\nu_{\text{start}} = 10^{-2}$ and $\rho = 0.3$; only $\nu_{\text{end}}$ is tuned. The network thus first learns an easy smooth solution and then follows it continuously toward the steep regime. A fixed viscosity is the special case $\nu_{\text{start}} = \nu_{\text{end}}$.

In a windowed (S2S) setting, $\nu_{\text{end}}$ may additionally be set \emph{per window}. This is appropriate when the windows are not equally difficult, as on the flow-over-a-hump benchmark, where shocks form progressively and only the late windows carry steep fronts, so that smooth windows may descend to a sharper front while shock-bearing windows retain a higher floor. It is inappropriate when the shock is present at constant amplitude in every window, as in the dam-break problem of Section~\ref{1d_dam}, where a uniform floor is the consistent choice. Both settings are compared in Sections~\ref{sssec:1ddam_refinement} and~\ref{sssec:curriculum}.

\subsubsection{Shock-capturing viscosity}
\label{sssec:shockcap1d_method}

The vanishing-viscosity curriculum spreads its dissipation uniformly in space. A complementary strategy keeps the dissipation at the shock and switches it off everywhere else. Localized artificial viscosity has already been used in PINNs, either as a viscosity map learned during training \cite{coutinho_physics-informed_2023} or through an analytical shock sensor based on the pressure gradient in the flow direction \cite{wassing_physics-informed_2025}, and the velocity divergence has been used to detect shocks and weight the PINN residual \cite{liu_discontinuity_2023}. Here, the  switch of von Neumann and Richtmyer \cite{vonneumann_method_1950} is adapted to the PINN residual of the SWEs, so that the artificial viscosity acts only where the flow compresses,
\begin{equation}
\nu_{\mathrm{art}}(x,t) = \alpha\,\Delta x^{2}\,\max(-\partial_{x} u,\, 0).
\label{eq:compvisc}
\end{equation}
This is the quadratic von Neumann--Richtmyer viscosity, with the dimensionless coefficient $\alpha$ in place of the square of their constant. The artificial viscosity is added to the momentum residual in divergence form, $\partial_{x}(\nu_{\mathrm{art}}\,\partial_{x} u)$, so that it activates at the compressive front and vanishes in rarefaction. The continuity equation is left unchanged and a single coefficient $\alpha$ sets the amount of dissipation. Since the PINN is mesh-free, $\Delta x$ is not a discretization step: it is taken as the spacing of the evaluation grid and acts only as a length scale that, together with $\alpha$, sets the width of the regularized front.

The bracket $\alpha\,\Delta x^{2}\max(-\partial_{x}u,0)$ has the dimension of a kinematic viscosity ($L^2/T$), which is what the non-conservative residual written in $u$ requires. The conservative residual, written in $hu$, instead requires the effective coefficient $h\nu_{\mathrm{art}}$ of dimension $L^3/T$, so the diffusive term becomes $\partial_{x}(h\nu_{\mathrm{art}}\,\partial_{x} u)$. This depth-weighted form recovers the original von Neumann--Richtmyer term, with the water depth $h$ playing the role of the density. Section~\ref{sssec:1ddam_robustness} shows that this conservative form gives the lowest errors on the dam break, and Section~\ref{sssec:2ddam_results} extends it to the curved front of the radial dam break.

\subsubsection{Shock-capturing viscosity in two dimensions}
\label{sssec:shockcap2d_method}

The compression switch in Eq.~\eqref{eq:compvisc} is expressed as the single derivative $-\partial_{x}u$. On a curved front seen from an arbitrary orientation, no single direction plays this role, so the switch must be re-adapted to remain meaningful in two dimensions. We present the adaptation in the conservative formulation used for the radial dam break of Section~\ref{sec:2d_dam}; the non-conservative case follows by setting $\phi = 1$ in Eq.~\eqref{eq:compvisc2d}.

Written in the conserved variables, with $m = hu$ and $n = hv$ the two momentum components, the regularized residual system reads
\begin{align}
r_c &= h_{t} + m_{x} + n_{y}, \label{eq:2ddam_rc}\\
r_u &= m_{t} + \Big(\frac{m^{2}}{h} + \frac{h^{2}}{2\,\mathrm{Fr}^2}\Big)_{\!x} + \Big(\frac{m n}{h}\Big)_{\!y} - \mathcal{V}_m, \label{eq:2ddam_ru}\\
r_v &= n_{t} + \Big(\frac{m n}{h}\Big)_{\!x} + \Big(\frac{n^{2}}{h} + \frac{h^{2}}{2\,\mathrm{Fr}^2}\Big)_{\!y} - \mathcal{V}_n, \label{eq:2ddam_rv}
\end{align}
where the cross-flux $m n/h$ couples the two momentum equations and $\mathcal{V}_m$, $\mathcal{V}_n$ collect the artificial-dissipation terms built below; the velocities $u = m/h$ and $v = n/h$ are recovered a posteriori from the network outputs.

Three points govern the adaptation. First, the switch must sense the \emph{velocity divergence}
\begin{equation}
D = \nabla\!\cdot\mathbf{u} = \partial_{x}u + \partial_{y}v,
\qquad \text{sensor } (-D)_+ ,
\label{eq:sensor2d}
\end{equation}
which is the trace of the velocity gradient and is therefore invariant under rotations and reflections, and invariant under a change of the Galilean frame.

Second, in the conservative formulation, the network outputs the momentum, so the dissipation is added as an isotropic artificial pressure $q$ inside the momentum flux, giving $\mathcal{V}_m = -\partial_{x}q$ and $\mathcal{V}_n = -\partial_{y}q$, with
\begin{equation}
q = \phi\, C\,\big[(-D)_+\big]^2,
\qquad \phi = h \text{ (conservative)}, \quad \phi = 1 \text{ (non-conservative)},
\label{eq:compvisc2d}
\end{equation}
the depth factor $\phi = h$ being the two-dimensional counterpart of the depth-weighted coefficient $h\nu_{\mathrm{art}}$ of Section~\ref{sssec:shockcap1d_method}. In one dimension, where $D = \partial_x u$, this artificial-pressure form is equivalent to the diffusion form $\partial_x(\nu_{\mathrm{art}}\,\partial_x u)$ of Eq.~\eqref{eq:compvisc}.

Third, the closure has a single coefficient $C$ of dimension $[L^2]$, set by the front thickness $\delta$ and the length scale $\Delta x$ of Section~\ref{sssec:shockcap1d_method},
\begin{equation}
C = \alpha\,\Delta x^{2} = \frac{\delta^2}{8},
\qquad \delta = \Delta x\sqrt{8\alpha}
\label{eq:Cparam}
\end{equation}
This coefficient can either be held fixed throughout training, in which case it is tuned through $\alpha$, as in one dimension, or be reduced during training by a shock-thickness continuation, in which case it is parametrized directly by $\delta$.

\emph{Shock-thickness continuation} is defined as the procedure in which the prescribed front thickness $\delta$ is reduced in successive stages, from a wide front that the network learns easily toward a sharp target thickness $\delta_{\min}$, each stage being initialized from the weights reached at the end of the previous one. It is a numerical continuation in the sense of~\cite{allgower_numerical_2012}, applied to a regularization parameter rather than a physical one. It is the shock-thickness counterpart of the vanishing-viscosity curriculum of Section~\ref{sssec:curriculum_method}, and it plays the same role for the curved front that the curriculum plays for a planar one: it keeps the target representable by the $C^\infty$ network throughout training. The target $\delta_{\min}$ cannot usefully go below the network's own resolution floor, measured a posteriori as the obtained front thickness $\delta_{\mathrm{obt}}$ (Section~\ref{sssec:2ddam_reference}).

Unlike the curriculum, which lowers its coefficient log-linearly at every step, the continuation proceeds as a staircase: $\delta$ is held constant over a block of iterations, then reduced. On the first S2S window, $\delta$ takes the values $\{2\delta_{\max},\, \delta_{\max},\, \delta_{\max}/2,\, \delta_{\max}/4,\, \delta_{\min}\}$, with iteration budgets in the ratios $1{:}1{:}1{:}2{:}4$, so that the sharpest stage receives the largest share of training; later windows repeat the sequence without the first stage, and the re-sweeps keep $\delta = \delta_{\min}$. The radial dam break of Section~\ref{sec:2d_dam} uses $\delta_{\max} = 0.19$ and $\delta_{\min} = 0.02$ in dimensionless units ($7.6$~m and $0.8$~m with $L^* = 40$~m).
The weights and optimizer state carry over between stages, with no re-initialization or warm-up. A staircase is preferred to a continuous ramp because the closure is strongly nonlinear in the solution and its sensor $(-D)_+$ changes at every step: holding $\delta$ fixed on each stage lets the network settle before the front is sharpened further.

\subsubsection{Quasi-Newton refinement (L-BFGS)}
\label{sssec:lbfgs}

First-order stochastic optimizers such as Adam reach a plateau on PINN objectives, whose loss landscapes are strongly anisotropic. A standard remedy is to follow the Adam phase with a limited-memory BFGS (L-BFGS) refinement \cite{liu_limited_1989}, a quasi-Newton method that builds an implicit approximation of the inverse Hessian from the $m$ most recent pairs.

The quasi-Newton phase is not universally beneficial. Section~\ref{sssec:1ddam_refinement} shows that in a problem where a shock is present from $t = 0^+$, minimizing an ill-posed strong-form residual by a second-order method smooths the shock rather than sharpening it, so that the training loss decreases while the true error increases. Its use must therefore be decided per problem rather than enabled by default.

\subsection{Algorithm implementation}

Our code was built on JAX \cite{bradbury_jax_2018} together with the JAXPI library \cite{wang_experts_2023}, which allows the implementation of PINNs. The PINN training runs were tracked with Weights \& Biases (WandB) \cite{biewald_weights_2020} and the visualizations were done with Matplotlib \cite{hunter_matplotlib_2007}. Optimization of hyperparameters was also done on WandB. The results were computed using a single NVIDIA A100 (40\,GB) GPU on one of the compute clusters of the  Digital Research Alliance of Canada. The computational cost was compared on the same GPU model. A typical training run takes on average between 1.5 and 2.5 hours to reach a good approximation. The code is available at \textit{github.com/ETS-GRANIT/SWE\_PINN}.

For the full double-precision configuration in Sections~\ref{sssec:1ddam_refinement}--\ref{sssec:1ddam_plateau} and \ref{sssec:fp64}--\ref{sssec:hump_summary}, unless otherwise stated, training is carried out in full double precision (FP64) rather than the solver's default single precision. Full double precision removes round-off limitations near steep gradients, is required for the stable behaviour of the L-BFGS curvature approximation, and is a prerequisite for the heavier strategies introduced above (BGSS, stabilized conservative formulation). This choice increases the per-iteration cost and the checkpoint size; the corresponding tradeoff, together with a precision-dependent implicit-regularization effect, is quantified in Section~\ref{sssec:fp64}.

All runs of this configuration use a single fixed random seed, which controls the network initialization, the random Fourier feature matrix $\mathbf{F}$, and the collocation sampler.

\section{Results}
\label{sec:results}

The results for the three SWE benchmarks are presented below: the flow over a hump, the 1D dam break and the 2D radial dam break.

\subsection{Evaluation metrics}
\label{ssec:metrics}
This section details the evaluation metrics used in the study. Throughout, a generic solution field is denoted as $f$; $f_{\mathrm{PINN}}$ is the PINN prediction and $f_{\mathrm{ref}}$ the reference. The same convention is used for every field ($h$, $u$, $v$, $hu$, $hv$).

\paragraph{Relative $L^2$}
The primary accuracy metric is the relative \( L^2 \) error on the complete spatio-temporal fields,
\begin{equation}
 \text{Relative } L^2_f \text{ error} = \frac{\| f_{\mathrm{PINN}} - f_{\mathrm{ref}} \|_2}{\| f_{\mathrm{ref}} \|_2}.
 \label{eq:l2error}
\end{equation}

For the velocity, the relative $L^2$ error is amplified by its normalization: the reference velocity vanishes over a large part of the domain (still water away from the waves), so that $\|u_{\mathrm{ref}}\|_2$ is small compared with $\|h_{\mathrm{ref}}\|_2$. A ratio $L^2_u/L^2_h$ between 5 and 20, as observed on the three benchmarks, therefore does not imply a velocity error larger by the same factor in absolute terms. For this reason, the range-normalized error of Eq.~\eqref{eq:rms_range} is reported alongside $L^2_u$.

\paragraph{Wave speed}
PINNs tend to produce smooth solutions and often struggle to represent sharp or discontinuous features \cite{fuks_limitations_2020}. The relative $L^2$ error is therefore complemented by the error on the characteristic wave speeds, which govern the propagation of information.

The dimensionless SWEs \eqref{eq:swe_nc_cont_adim}--\eqref{eq:swe_nc_y_mom_adim} form a hyperbolic system whose characteristic speeds are the eigenvalues of the flux Jacobian,
\begin{equation}
\lambda_- = u - \frac{\sqrt{h}}{\mathrm{Fr}},
\qquad
\lambda_+ = u + \frac{\sqrt{h}}{\mathrm{Fr}},
\label{eq:wave_speeds}
\end{equation}
corresponding to the left- and right-propagating waves, respectively. Both speeds are computed pointwise from the PINN and reference fields, and their mean absolute error is normalized by the mean magnitude of the reference speed, so that $\xi_\pm$ is a percentage,
\begin{equation}
\xi_{\pm}
= \frac{\big\langle \left| \lambda_{\pm}^{\mathrm{PINN}} - \lambda_{\pm}^{\mathrm{ref}} \right| \big\rangle}
       {\big\langle \left| \lambda_{\pm}^{\mathrm{ref}} \right| \big\rangle}
\times 100,
\label{eq:wave_speed_error}
\end{equation}
where $\langle \cdot \rangle$ denotes averaging over the spatial and temporal domains.

\paragraph{Mass conservation}
Global mass conservation is measured by the mean absolute percentage error (MAPE) of the total water mass over time relative to the initial state. The total mass predicted at time $t_j$ is
\begin{equation}
M_{\mathrm{PINN}}(t_j)
= \sum_{i=1}^{N_x} h_{\mathrm{PINN}}(x_i,t_j)\, \Delta x,
\end{equation}
where $\Delta x$ is the uniform spatial grid spacing. Writing $M_0$ for the reference mass at the initial time, the absolute percentage mass error at time $t_j$ is
\begin{equation}
\varepsilon_M(t_j)
= \left| \frac{M_{\mathrm{PINN}}(t_j) - M_0}{M_0} \right| \times 100,
\end{equation}
and $\mathrm{MAPE}_{\mathrm{mass}}$ over the whole simulation is its mean,
\begin{equation}
\text{MAPE}_{\mathrm{mass}}
= \frac{1}{N_t} \sum_{j=1}^{N_t} \varepsilon_M(t_j),
\label{eq:mass_mape}
\end{equation}
where $N_t$ is the number of time steps evaluated.

\paragraph{Shock-oriented metrics}
The relative $L^2$ error divides by $\|f_{\mathrm{ref}}\|_2$, which is small for a field that vanishes over most of the domain. It is therefore complemented by metrics that are normalized by the amplitude of the field or specific to the discontinuity.

The range-normalized root-mean-square error rescales the error by the physical amplitude of the field rather than by its $L^2$ norm,
\begin{equation}
\mathrm{RMS/range}_f = \frac{\mathrm{RMSE}_f}{\max f_{\mathrm{ref}} - \min f_{\mathrm{ref}}},
\qquad
\mathrm{RMSE}_f = \Big( \big\langle (f_{\mathrm{PINN}} - f_{\mathrm{ref}})^2 \big\rangle \Big)^{1/2},
\label{eq:rms_range}
\end{equation}
where $\mathrm{RMSE}_f$ is the root-mean-square error of the field $f$ and $\langle\cdot\rangle$ averages over the space--time grid. For the velocity, the depth-weighted relative error $\varepsilon_u^h = \|\sqrt{h}\,(u_{\mathrm{PINN}} - u_{\mathrm{ref}})\|_2 / \|\sqrt{h}\,u_{\mathrm{ref}}\|_2$ is also reported; it remains well defined near dry states.

The resolution of the discontinuity itself is characterized by the relative total-variation error
\begin{equation}
\Delta\mathrm{TV}/\mathrm{TV}_f = \frac{\big|\,\mathrm{TV}(f_{\mathrm{PINN}}) - \mathrm{TV}(f_{\mathrm{ref}})\,\big|}{\mathrm{TV}(f_{\mathrm{ref}})},
\qquad
\mathrm{TV}(f) = \sum_{i=1}^{N_x-1} |f_{i+1} - f_i|,
\label{eq:dtv}
\end{equation}
where the index $i$ runs over adjacent points of the spatial grid at a fixed time, and $\mathrm{TV}$ is summed over all evaluation instants; in 2D, the differences are taken along both $x$ and $y$. This error is small when the front is well-resolved, and grows when the front is over-diffused (total variation too low) or oscillatory (too high).

The overshoot ratio measures the largest spurious excursion of the prediction beyond the range of the reference profile, normalized by that range,
\begin{equation}
\mathrm{OS/range}_f = \frac{\max\!\big(0,\ \max f_{\mathrm{PINN}} - \max f_{\mathrm{ref}},\ \min f_{\mathrm{ref}} - \min f_{\mathrm{PINN}}\big)}{\max f_{\mathrm{ref}} - \min f_{\mathrm{ref}}},
\label{eq:osrange}
\end{equation}
In 1D, the maxima and minima are taken over the complete space--time field; in 2D, $\mathrm{OS/range}_f$ is evaluated at each instant against the reference range at that instant, and the largest value over time is reported. $\mathrm{OS/range}_f$ vanishes for a prediction contained within the reference envelope and grows with Gibbs-type over- or undershoot at the front. In 1D, the front lag is the distance between the positions of $\max_x|\partial_x h|$ in the PINN and reference profiles, averaged over time and normalized by the domain width.

\subsection{Flow over a hump}
\label{ssec:swe_hump}
This section reports the results for the propagation of a wave over a hump. The scenario models a Gaussian water column that collapses under gravity, the resulting waves propagating over a Gaussian-shaped bathymetry. A closely related problem was studied in \cite{leiteritz_learning_2021}; the present configuration differs by its boundary conditions.

The spatial domain is $x \in [-1,1]~\mathrm{m}$ and the time interval $t \in [0,1]~\mathrm{s}$, with gravitational acceleration $g = 3.5~\mathrm{m\,s^{-2}}$. The initial conditions are
\[
\begin{aligned}
b(x) &= 0.8 \cdot \exp\left(-\frac{x^2}{0.2^2}\right) - 1, \\
h(x,0) &= 0.2 \cdot \exp\left(-\frac{(x+0.4)^2}{0.2^2}\right) - b(x), \\
u(x,0) &= 0,
\end{aligned}
\]
where $b(x)$ is the bathymetry (a Gaussian hump) and $h(x,0)$ is the initial water column that subsequently collapses under gravity. The initial velocity is set to zero.
The boundary conditions are imposed as
\[
u(-1,t) = u(1,t) = 0.
\]
The characteristic values used to nondimensionalize the problem are $U^*=3.5~\mathrm{m/s}$, $L^*=2~\mathrm{m}$ and $H^*=1~\mathrm{m}$.

The PINN predictions are compared against a reference solution computed with the finite-volume package \textit{PyClaw} \cite{ketcheson_pyclaw_2012}, following a slight modification of its standard 1D SWE example. The reference uses a Riemann solver and is interpolated onto the evaluation grid of the PINN.

\begin{figure}[H]
    \centering
    \includegraphics[width=0.75\linewidth]{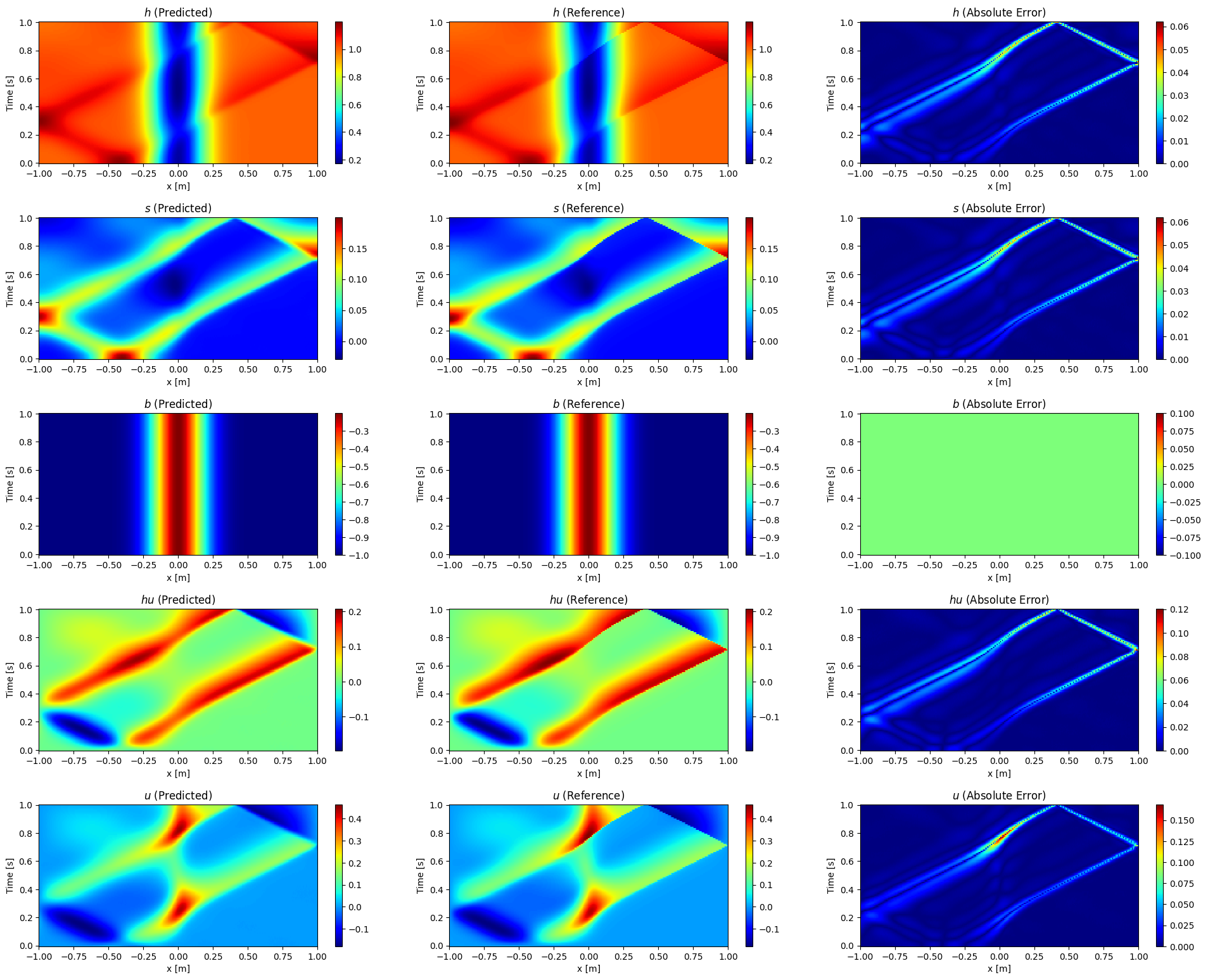}
    \caption{Flow over a hump: plain PINN with the non-conservative formulation (left), reference (middle) and absolute error (right)}.
    \label{fig:hump_plain}
\end{figure}

The accuracy of the predictions is evaluated by comparing the water depth $h$ and velocity $u$ with the reference solution. Figure~\ref{fig:hump_plain} illustrates the results obtained with a plain PINN trained with the non-conservative formulation, along with the absolute error. An animation of the results is available on GitHub at \textit{github.com/ETS-GRANIT/SWE\_PINN}.
Figure~\ref{fig:hump_plain} shows that the plain PINN captures the dynamics of the problem over variable bathymetry, with $L^2_u=12.8\%$ and $L^2_h=0.63\%$. The largest discrepancies are concentrated near the wave front, where the gradients are steepest. The mass error is $\mathrm{MAPE}_{\mathrm{mass}} = 0.027\%$, and the wave-speed errors are $\xi_+ = 0.80\%$ and $\xi_- = 0.40\%$. The global dynamics are therefore captured, whereas the steep wavefront, particularly in the velocity, is not.

\subsubsection{Baseline configuration}
\label{sssec:hump_imp_abl}

The impact and ablation studies for this benchmark were carried out in \cite{mullins_benchmarking_2026} in single precision (FP32), the regime originally used by the solver. Among the enhancements screened one at a time, S2S training and random Fourier features are the most effective, S2S giving the largest reduction of the $L^2$ error. The PirateNet architecture~\cite{wang_piratenets_2025} does not stand out in isolation but is more robust to the choice of hyperparameters than the MMLP, which makes it the backbone once the enhancements are combined. Uniform random sampling of the collocation points is kept, as is the non-conservative formulation, the most robust of the three formulations in that regime; the conservative formulation is revisited in full double precision in Section~\ref{sssec:conservative_hump}.

The \emph{baseline PirateNet configuration} combines random Fourier features, RWF (mean $\mu = 0.5$), causal training, gradient-norm balancing and PI-init, and is trained on the non-conservative formulation with uniform random sampling; its hyperparameters are listed in Table~\ref{tab:hp_refined}. It is trained over the entire time interval at once (mono-domain, without S2S) and is the baseline against which the strategies below are measured: full double precision, S2S, BGSS and the vanishing-viscosity curriculum (Sections~\ref{sssec:fp64}--\ref{sssec:hump_summary}).

\subsubsection{Double-precision training}
\label{sssec:fp64}

By default, the solver trains in single precision (FP32), for speed and GPU memory; double precision (FP64) was only enabled for the final L-BFGS refinement, whose Hessian approximation is sensitive to round-off. Since shock fronts induce steep gradients, FP32 round-off accumulated over tens of thousands of Adam iterations may limit the accuracy near discontinuities, and the entire training is therefore carried out in FP64. L-BFGS is then applied as a refinement phase after the Adam iterations; full-FP64 Adam followed by L-BFGS is used throughout the remainder of this section.

\begin{figure}[H]
    \centering
    \includegraphics[width=0.32\linewidth]{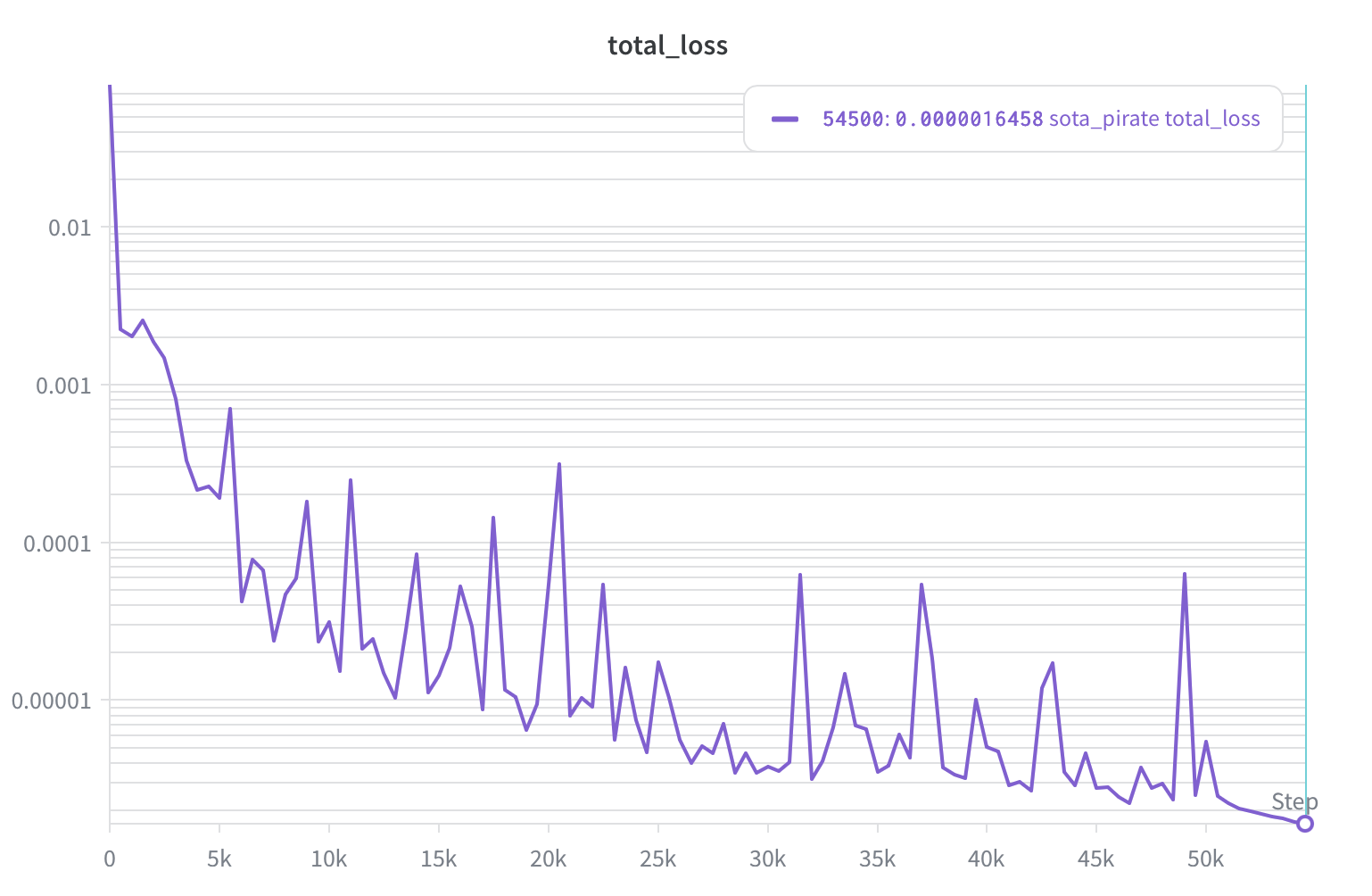}
    \includegraphics[width=0.32\linewidth]{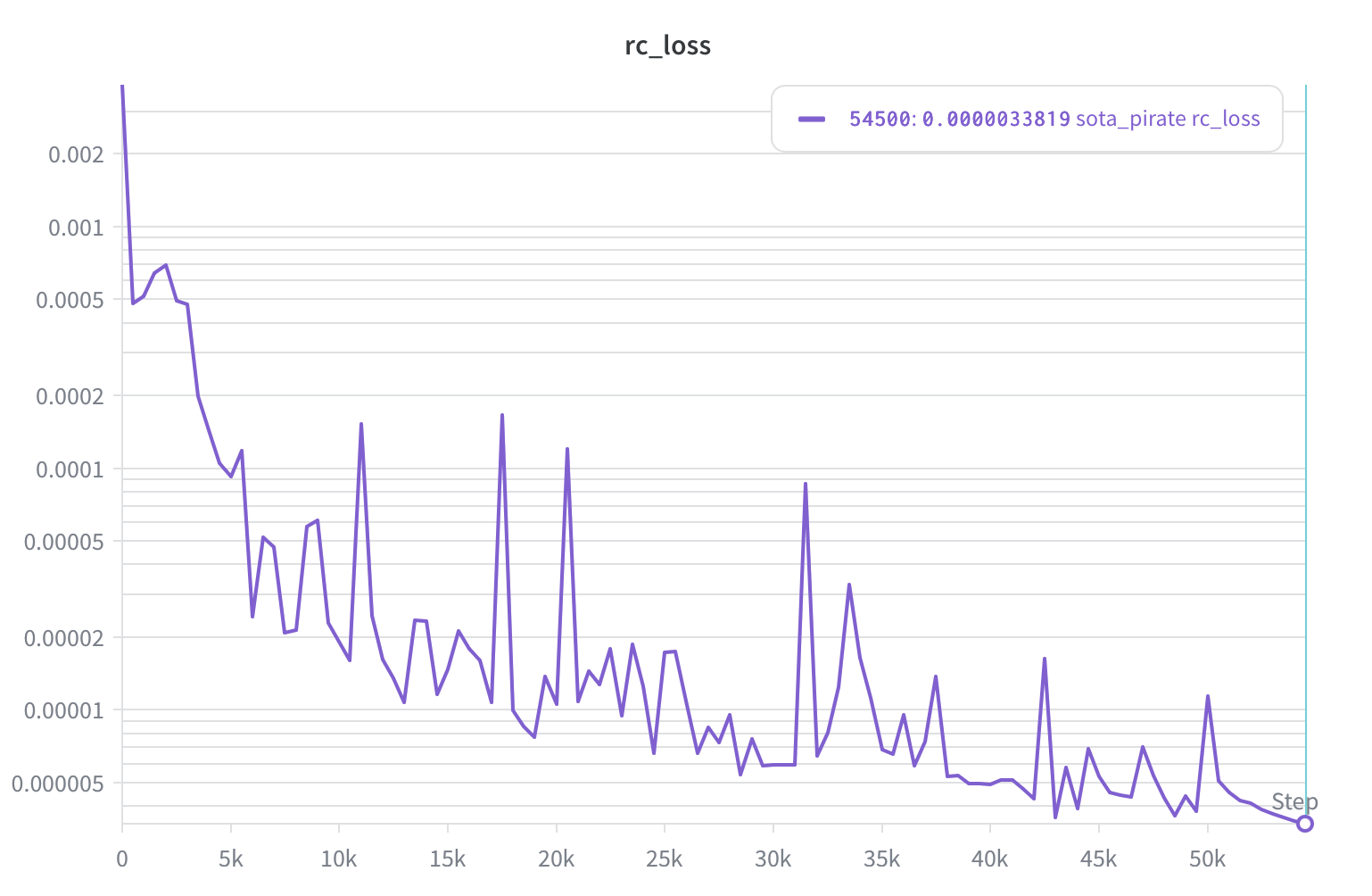}
    \includegraphics[width=0.32\linewidth]{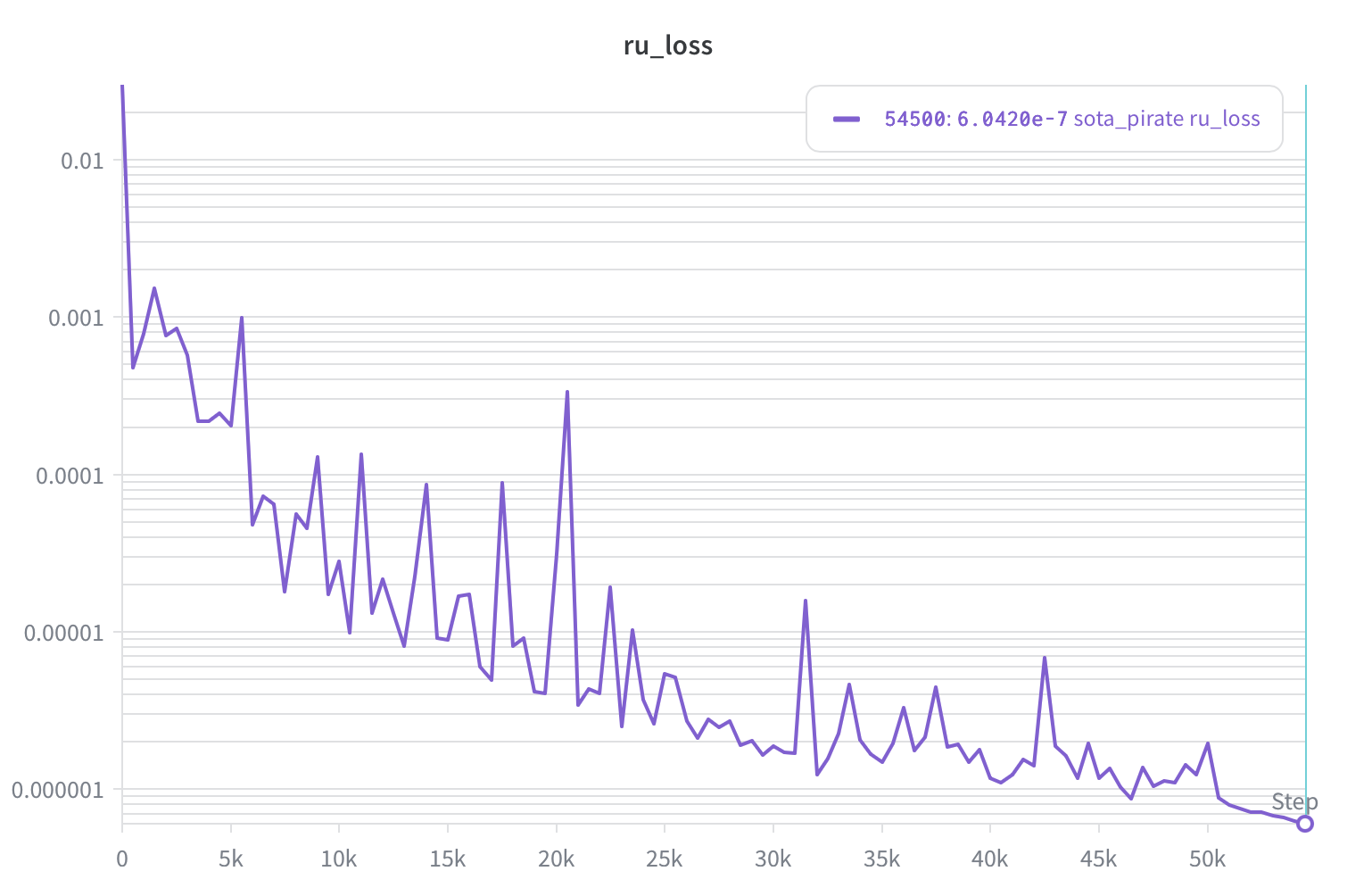}
    \caption{Full FP64 training of the baseline PirateNet configuration (50k Adam + 5k L-BFGS). Left: total loss (log scale), reaching $1.65\times10^{-6}$; the periodic spikes reflect the adaptive (GradNorm/causal) reweighting, not instability. Center and right: per-equation residuals (continuity and momentum); the continuity residual is the limiting term.}
    \label{fig:fp64_loss}
\end{figure}

The total loss decreases by nearly five orders of magnitude (Figure~\ref{fig:fp64_loss}): a rapid initial descent is followed by a slow decrease and a further drop during the L-BFGS phase. The continuity residual dominates the momentum residual, and the initial- and boundary-condition losses are three to five orders of magnitude lower, so the remaining loss is concentrated in the PDE residual.

With the baseline configuration (50k Adam + 5k L-BFGS iterations), full FP64 gives $L^2_u = 6.37\%$ and $L^2_h = 0.288\%$. To test whether this is an optimization limit, training was extended to 100k Adam and 20k L-BFGS iterations. The total loss decreases from $1.65\times10^{-6}$ to $9.01\times10^{-7}$, while $L^2_u$ moves only from $6.37\%$ to $6.31\%$ and $L^2_h$ from $0.288\%$ to $0.284\%$ (Table~\ref{tab:fp64_plateau}). Beyond about $50$k iterations, the loss keeps decreasing while the relative errors stagnate; the remaining error is concentrated at the shock fronts (Figure~\ref{fig:sweep_map}).

\begin{table}[H]
    \centering
    \setlength{\tabcolsep}{8pt}
    \begin{tabular}{l c c c}
        \hline
        Configuration & Iterations (Adam + L-BFGS) & $L^2_u$ (\%) & $L^2_h$ (\%) \\
        \hline
        Baseline PirateNet configuration & 50k + 5k & 6.37 & 0.288 \\
        Same, longer training & 100k + 20k & 6.31 & 0.284 \\
        \hline
    \end{tabular}
    \caption{Full FP64: increasing the training budget lowers the loss but leaves the relative errors almost unchanged.}
    \label{tab:fp64_plateau}
\end{table}

\subsubsection{Sequence-to-sequence}
\label{sssec:s2s_fp64}

S2S training decomposes the time interval $[0,T=1\,\text{s}]$ into five windows of width $0.2$\,s, each trained in full FP64 with the budget of the baseline PirateNet configuration. The predicted state at the end of a window is passed as the initial condition of the next (hard restart), and PI-init is used only on the first window. The error accumulates from one window to the next (Table~\ref{tab:s2s_windows}): $L^2_u$ grows from $0.62\%$ on the first window to $5.58\%$ on the last, which remains below the mono-domain value. The global errors are $L^2_u = 3.85\%$, $L^2_h = 0.193\%$ and $L^2_{hu} = 4.38\%$, against $6.37\%$ and $0.288\%$ for the mono-domain baseline, a reduction of about $40\%$ on the velocity.

\begin{table}[H]
    \centering
    \setlength{\tabcolsep}{10pt}
    \begin{tabular}{c c c}
        \hline
        Window & $L^2_u$ (\%) & $L^2_h$ (\%) \\
        \hline
        1 & 0.62 & 0.020 \\
        2 & 1.56 & 0.097 \\
        3 & 3.19 & 0.169 \\
        4 & 4.32 & 0.212 \\
        5 & 5.58 & 0.323 \\
        \hline
        Global & \textbf{3.85} & \textbf{0.193} \\
        \hline
    \end{tabular}
    \caption{Per-window and global $L^2$ errors for S2S (5 windows, full FP64). The error accumulates through the hard restart, but the global error stays well below the worst window.}
    \label{tab:s2s_windows}
\end{table}

\subsubsection{Block Gauss--Seidel sweeping}
\label{sssec:sweep}

BGSS is applied on top of S2S to reduce the error accumulated through the hard restart. Four re-sweeps are applied with a budget divisor $d = 10$: sweep~0 is the S2S pass, and each re-sweep reloads window $k$ from its checkpoint of the previous sweep and refines it, with the loss weights frozen during the L-BFGS phase.

The global error does not decrease monotonically across sweeps (Table~\ref{tab:sweep}). Sweep~0 gives $L^2_u = 3.71\%$, close to the $3.85\%$ of the S2S run of Section~\ref{sssec:s2s_fp64}. Sweep~1 increases the global error ($3.71\% \to 3.83\%$), sweeps~2 and~3 lower it to $3.15\%$, and sweep~4 raises it to $3.21\%$. The lowest error is therefore reached at sweep~3, not at the last sweep, so the sweep must be selected. The changes are confined to the last two windows: on windows~1 to~3, $L^2_u$ varies by at most $0.05$ percentage points (pt) across sweeps, while window~5 improves from $5.25\%$ to $3.34\%$ ($-36\%$) and window~4 degrades from $4.29\%$ to $4.65\%$. Restarting each window with a reduced budget and a reset Adam state perturbs the windows that had already converged, but the gain on the last window outweighs this degradation.

\begin{table}[H]
    \centering
    \small
    \setlength{\tabcolsep}{4pt}
    \begin{tabular}{c cc cc cc cc cc}
        \hline
        & \multicolumn{2}{c}{Sweep 0} & \multicolumn{2}{c}{Sweep 1} & \multicolumn{2}{c}{Sweep 2} & \multicolumn{2}{c}{Sweep 3} & \multicolumn{2}{c}{Sweep 4} \\
        Win. & $L^2_u$ & $L^2_h$ & $L^2_u$ & $L^2_h$ & $L^2_u$ & $L^2_h$ & $L^2_u$ & $L^2_h$ & $L^2_u$ & $L^2_h$ \\
        \hline
        1 & 0.60 & 0.019 & 0.64 & 0.019 & 0.62 & 0.019 & 0.64 & 0.020 & 0.63 & 0.019 \\
        2 & 1.53 & 0.096 & 1.55 & 0.096 & 1.54 & 0.095 & 1.55 & 0.095 & 1.54 & 0.095 \\
        3 & 3.16 & 0.167 & 3.21 & 0.169 & 3.19 & 0.168 & 3.17 & 0.168 & 3.21 & 0.169 \\
        4 & 4.29 & 0.210 & 5.11 & 0.234 & 5.02 & 0.232 & 4.65 & 0.222 & 4.56 & 0.221 \\
        5 & 5.25 & 0.274 & 4.97 & 0.315 & 3.67 & 0.235 & 3.34 & 0.215 & 3.61 & 0.227 \\
        \hline
        Glob. & 3.71 & 0.177 & 3.83 & 0.196 & 3.37 & 0.171 & \textbf{3.15} & \textbf{0.163} & 3.21 & 0.167 \\
        \hline
    \end{tabular}
    \caption{Per-window and per-sweep $L^2$ errors (\%), five-window scheme (full FP64). Sweep~0 is the S2S pass (full budget); sweeps~1 to~4 are BGSS re-sweeps at a budget divisor $d = 10$. Sweep~3 (bold) is the optimum.}
    \label{tab:sweep}
\end{table}

\begin{figure}[H]
    \centering
    \includegraphics[width=0.75\linewidth]{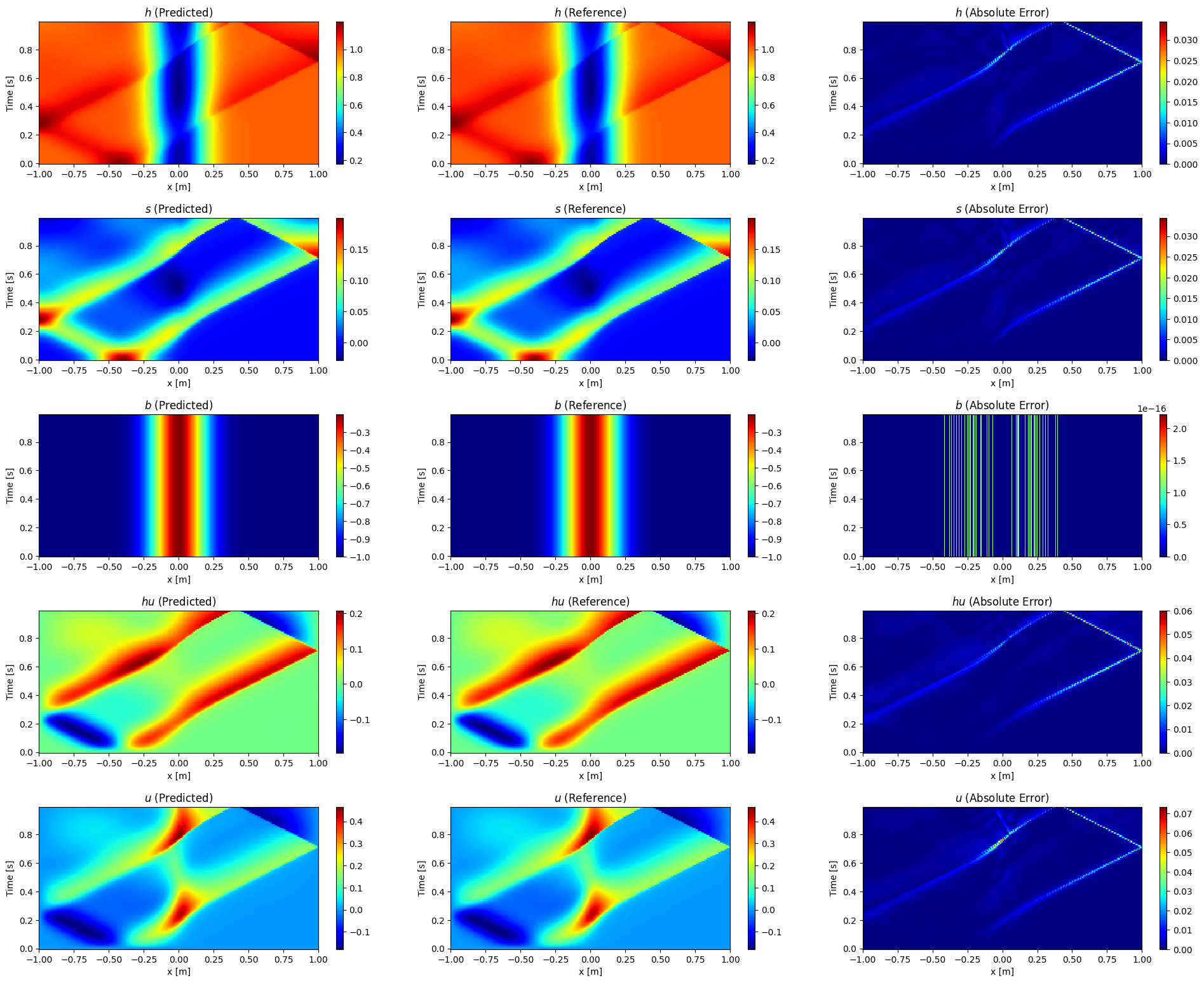}
    \caption{BGSS sweep 3: spatio-temporal maps of $h$, the free surface $s$ of~\eqref{eq:free_surface}, $b$, $hu$ and $u$, prediction (left), PyClaw reference (center), absolute error (right). The error localizes on the characteristic shock lines; $b$ stays at the machine precision.}
    \label{fig:sweep_map}
\end{figure}

At sweep~3, the global errors are $L^2_u = 3.15\%$, $L^2_h = 0.163\%$ and $L^2_{hu} = 3.79\%$, a reduction of about $51\%$ on the velocity relative to the mono-domain baseline ($6.37\%$). The error is confined to the shock trajectories in the $(x,t)$ plane (Figure~\ref{fig:sweep_map}), with no visible discontinuity at the window junctions.

\subsubsection{Vanishing-viscosity curriculum}
\label{sssec:curriculum}

The vanishing-viscosity curriculum (Section~\ref{sssec:curriculum_method}) lowers the artificial viscosity from $\nu_{\text{start}} = 10^{-2}$ to a floor $\nu_{\text{end}}$ during training, so that the front to be represented by the $C^\infty$ network sharpens progressively. The curriculum modifies the residual itself, whereas S2S and BGSS change how the time interval is trained.

The floor $\nu_{\text{end}}$ is the sensitive parameter. A fixed viscosity $\nu = 10^{-2}$ drives the loss to $\sim 10^{-8}$ while $L^2_u \approx 42\%$: the network solves an over-regularized equation. A uniform floor of $10^{-5}$ gives the lowest errors on the first four windows but $10.4\%$ on the fifth, where the wave collision after the wall reflection produces the steepest fronts. The floor is therefore set per window: $10^{-5}$ on windows 1--4 and $10^{-4}$ on window 5. This configuration gives $L^2_u = 3.25\%$, below S2S without the curriculum ($3.85\%$), with the error localized on the wave fronts.

The curriculum regularizes the residual and BGSS reduces the error between windows, and their gains add (Table~\ref{tab:strategy_progression}). BGSS re-sweeps are applied on top of the curriculum, each window being refined with the viscosity held at the floor reached at the end of sweep~0. Three budget divisors $d$ (Section~\ref{sssec:sweep_method}) give similar errors: $L^2_u = 2.68\%$ for $d = 10$, $2.65\%$ for $d = 5$ and $2.57\%$ for $d = 2$. The spread over a fivefold change of budget is $0.11$~pt, so the re-sweep budget is not the limiting factor, and the cheapest setting, $d = 10$ ($L^2_u = 2.68\%$), is kept.

\begin{table}[H]
    \centering
    \setlength{\tabcolsep}{8pt}
    \begin{tabular}{l c c c}
        \hline
        Strategy & $L^2_u$ (\%) & $L^2_h$ (\%) & $L^2_{hu}$ (\%) \\
        \hline
        Mono-domain baseline & 6.37 & 0.288 & --- \\
        S2S (5 windows) & 3.85 & 0.193 & 4.38 \\
        S2S + BGSS ($d = 10$) & 3.15 & 0.163 & 3.79 \\
        S2S + curriculum (per window) & 3.25 & 0.165 & 3.84 \\
        S2S + curriculum + BGSS ($d = 10$) & 2.68 & 0.131 & 3.01 \\
        S2S + curriculum + BGSS ($d = 5$) & 2.65 & 0.131 & 2.99 \\
        S2S + curriculum + BGSS ($d = 2$) & \textbf{2.57} & \textbf{0.122} & \textbf{2.95} \\
        \hline
    \end{tabular}
    \caption{Progression of the strategies on the flow over a hump (baseline PirateNet configuration, full FP64). Global $L^2$ errors, single seed. The three budget divisors give errors within $0.11$~pt; the lowest values are in bold. The curriculum combined with BGSS reduces $L^2_u$ by $58\%$ relative to the mono-domain baseline.}
    \label{tab:strategy_progression}
\end{table}

\begin{figure}[H]
    \centering
    \includegraphics[width=\linewidth]{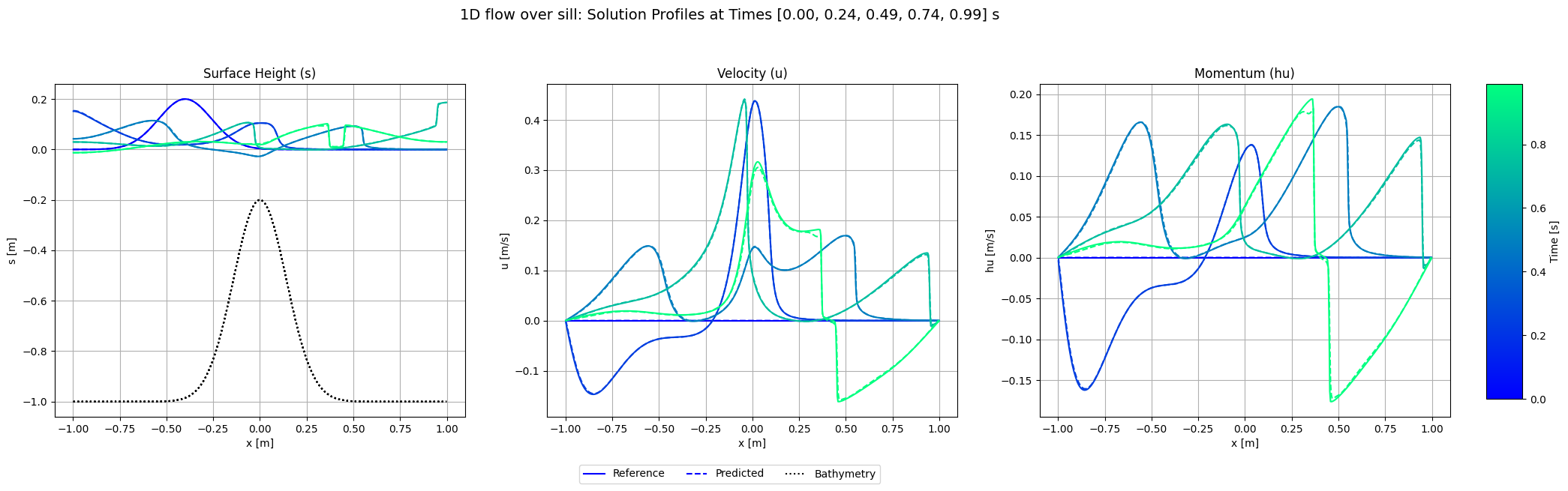}
    \caption{Flow over a hump, lowest-error configuration (S2S + curriculum + BGSS, $d = 2$, $L^2_u = 2.57\%$): solution profiles at $t = 0.00, 0.24, 0.49, 0.74, 0.99$~s for the surface height $s$, velocity $u$ and momentum $hu$. Solid lines: PyClaw reference; dashed lines: PINN prediction; dotted lines: bathymetry. The predicted profiles track the reference through the wall reflection and the wave collision, the residual departure being confined to the steep fronts.}
    \label{fig:hump_timeslices}
\end{figure}

The solution profiles of the lowest-error configuration ($d = 2$, $L^2_u = 2.57\%$) are shown in Figure~\ref{fig:hump_timeslices}: the predicted and reference curves are visually superposed for $s$, $u$ and $hu$, with only slight rounding at the steepest fronts.

\subsubsection{Conservative versus non-conservative formulation}
\label{sssec:conservative_hump}

All the strategies above use the non-conservative formulation $(h,u)$. That formulation is now compared with the conservative formulation $(h, hu)$, trained with the same configuration (per-window curriculum combined with BGSS, five windows, same budget divisor). For finite-volume schemes, the conservative formulation guarantees the correct shock speed through the Rankine--Hugoniot conditions \cite{toro_riemann_2016}, so switching to conserved variables would lower the front error if the formulation were the limiting factor. A PINN, however, minimizes the residual of the strong (differential) form at collocation points and never discretizes the integral form on which the Lax--Wendroff theorem relies; for a smooth solution, the two formulations are algebraically identical.

The regularized SWEs are written in the conserved variables $\mathbf{U} = (h, hu)^\top$ of Section~\ref{ssec:swe_cons_adim}, Eq.~\eqref{eq:swe_cons_adim}. The network outputs the conserved variables, and the velocity is derived as $u = hu/h$. The division by the depth is confined to the flux term and to the evaluation of $u$, and does not appear in the initial or boundary conditions. The depth remained positive throughout training, and no NaN-type instability was observed.

With $hu$ as a network output, the continuity equation $\partial_t h + \partial_x(hu) = 0$ inherently assures mass conservation, and the conservative formulation gives the lowest $\mathrm{MAPE}_{\mathrm{mass}}$ on the hump: $0.0080\%$, against $0.0098\%$ for the best non-conservative run.

For the velocity error, the non-conservative formulation gives the lowest value (Table~\ref{tab:conservative}). Diffusing $u$ instead of $hu$ in the conservative formulation lowers $L^2_u$ from $3.07\%$ to $2.87\%$, so the choice of diffused variable accounts for about $0.2$~pt of the $0.5$~pt gap; the remaining $0.3$~pt comes from the conservative flux. The conservative formulation gives the lowest mass error, and the non-conservative formulation the lowest $L^2$ errors.

\begin{table}[H]
    \centering
    \setlength{\tabcolsep}{7pt}
    \begin{tabular}{l l c c c}
        \hline
        Formulation & Diffused term & $L^2_u$ (\%) & $L^2_h$ (\%) & $L^2_{hu}$ (\%) \\
        \hline
        Non-conservative $(h,u)$ & $\nu\,\partial_{xx}u$ & \textbf{2.57} & 0.122 & 2.95 \\
        Conservative $(h,hu)$ & $\nu\,\partial_{xx}(hu)$ & 3.07 & 0.156 & 3.48 \\
        Conservative $(h,hu)$ & $\nu\,\partial_{xx}u$ & 2.87 & 0.139 & 3.07 \\
        \hline
    \end{tabular}
    \caption{Comparison of the two formulations with the same configuration (curriculum and BGSS, five windows, same budget divisor, single seed). The diffused variable accounts for about $0.2$~pt of the gap and the conservative flux for the remaining $0.3$~pt.}
    \label{tab:conservative}
\end{table}

Both formulations give similar velocity errors ($2.57$--$3.07\%$, Table~\ref{tab:conservative}): changing the flux does not lower the error. The shock-speed guarantee of the conservative formulation relies on the integral form of the conservation laws, which a strong-form PINN does not discretize. The conservative formulation provides the correct flux and the lowest mass error, but not the discrete mechanism that captures the shock in a finite-volume scheme.

\subsubsection{Summary}
\label{sssec:hump_summary}

Starting from a mono-domain velocity error of $6.37\%$, the combined strategies reduce $L^2_u$ to $2.68\%$, with $L^2_h = 0.131\%$, $\mathrm{MAPE}_{\mathrm{mass}}$ below $0.01\%$ and wave-speed errors within about $1\%$ at the wall-interaction instant. The range-normalized velocity error is $0.4\%$ (Eq.~\eqref{eq:rms_range}), and the front shows no measurable overshoot ($\mathrm{OS/range} < 0.03\%$). S2S reduces the error accumulated over time ($6.37\% \to 3.85\%$), BGSS the error remaining between windows ($\to 3.15\%$), and the vanishing-viscosity curriculum the error at the front ($3.25\%$). Combined, the curriculum and BGSS give $2.68\%$ ($-58\%$ relative to the mono-domain baseline, $-30\%$ relative to S2S alone). The error is confined to thin oblique lines that coincide with the shock trajectories in the $(x,t)$ plane.

The largest gains at the shock come from shortening the time horizon (S2S) and from regularizing the residual (vanishing-viscosity curriculum).

\subsection{1D dam break}
\label{1d_dam}

The second benchmark is the 1D dam break over a wet bed (Stoker problem): a dam separating two regions of unequal, nonzero water depth is removed instantaneously. Because the downstream region is wet, the solution combines a rarefaction wave traveling upstream and a shock traveling downstream. The coexistence of a smooth wave and a discontinuity in a single field makes this a standard benchmark for discontinuity-capturing methods. It is solved with the non-conservative formulation, and the conservative formulation is compared in Sections~\ref{sssec:1ddam_plateau} and~\ref{sssec:1ddam_robustness}.

At the initial time $t = 0$, the water depth is discontinuous at the dam location $x_0 = 0$, while the velocity field is initialized to zero throughout the domain. The initial conditions are
\[
h(x,0) =
\begin{cases}
h_0, & x \leq x_0, \\
h_d, & x > x_0,
\end{cases}
\qquad
u(x,0) = 0 \, \text{m/s},
\]
where $h_0 = 10\,\text{m}$ is the initial water depth upstream of the dam and $h_d = 5\,\text{m}$ is the downstream depth. The gravitational acceleration is $g = 9.81\,\mathrm{m\,s^{-2}}$ and the bed is flat, $b \equiv 0$, so that the bathymetry source term of \eqref{eq:swe_nc_x_mom_adim} vanishes.

The computational domain is $x \in [-50, 50]\,\text{m}$ and $t \in [0, 4]\,\text{s}$. Errors are evaluated on a uniform grid of $N_x = 500$ points and $N_t = 101$ instants, so that $\Delta x \approx 0.2\,\text{m}$; an \emph{evaluation cell} denotes a cell of this grid. The characteristic values used to nondimensionalize the problem are $L^* = 100\,\text{m}$, $H^* = 10\,\text{m}$ and $U^* = \sqrt{g H^*} = 9.905\,\text{m/s}$, hence $\mathrm{Fr} = 1$. Dirichlet conditions are imposed at both ends, $h(-50,t) = h_0$, $h(50,t) = h_d$ and $u(\pm 50, t) = 0$; they remain consistent with the exact solution at all times, since neither the rarefaction head nor the shock reaches a boundary before $t = 4\,\text{s}$.

For this configuration, an analytical solution to the Riemann problem is available. The exact solution, adopted to evaluate the accuracy of the PINN predictions, follows the formulation presented in \cite{castro-orgaz_ideal_2019} and is due to Stoker \cite{stoker_water_1957}. It consists of three waves separating four constant states: a rarefaction fan traveling upstream, whose head recedes at $-\sqrt{g h_0}$ and across which the profile is smooth; a constant intermediate state $(h_A, u_A)$; and a shock traveling downstream at constant celerity $C_B$, across which $h$ jumps from $h_A$ to $h_d$ and $u$ from $u_A$ to $0$. The intermediate state and the shock celerity solve the Rankine--Hugoniot system \cite{toro_riemann_2016}; the resulting constants are collected in Table~\ref{tab:stoker_constants} and used throughout the analysis below.

\begin{table}[H]
  \centering
  \setlength{\tabcolsep}{10pt}
  \begin{tabular}{l l c}
    \hline
    Quantity & Expression & Value \\
    \hline
    Upstream celerity        & $\sqrt{g h_0}$                        & $9.905$ m/s \\
    Intermediate depth       & $h_A$                                 & $7.269$ m \\
    Intermediate velocity    & $u_A = 2\sqrt{g h_0} - 2\sqrt{g h_A}$ & $2.920$ m/s \\
    Shock celerity           & $C_B$                                 & $9.354$ m/s \\
    Jump amplitude           & $h_A - h_d$                           & $2.269$ m \\
    Shock position at $t = 4$ s & $C_B\,t$                           & $37.4$ m \\
    \hline
  \end{tabular}
  \caption{Constants of the Stoker solution for $h_0 = 10$~m, $h_d = 5$~m, $g = 9.81$~m\,s$^{-2}$.}
  \label{tab:stoker_constants}
\end{table}

This benchmark isolates the error due to the discontinuity: the shock exists from $t = 0^+$ at constant amplitude, so no time window is free of it, and a single field contains both a smooth region (the rarefaction) and a discontinuity (the shock), which, with the analytical reference, lets the error be attributed to the shock.

A baseline configuration is first fixed (Section~\ref{sssec:1ddam_imp_abl}) and refined with full double precision and the vanishing-viscosity curriculum (Section~\ref{sssec:1ddam_refinement}). Section~\ref{sssec:1ddam_plateau} shows that no single modification reduces the error localized at the shock, and Section~\ref{sssec:1ddam_robustness} shows that combining the conservative formulation with the shock-capturing viscosity reduces it.

\subsubsection{Baseline configuration}
\label{sssec:1ddam_imp_abl}

The impact and ablation studies for this benchmark were carried out in \cite{mullins_benchmarking_2026}. S2S training is the enhancement that allows the plain PINN to represent the discontinuities of this problem, and the PirateNet architecture~\cite{wang_piratenets_2025} outperforms the plain PINN when combined with the other enhancements.

At a fixed budget of four S2S windows and $100$k Adam iterations per window, the best configuration of \cite{mullins_benchmarking_2026} gives $L^2_h = 1.33\%$ and $L^2_u = 7.74\%$. This configuration is the baseline for the refinements below.

\subsubsection{Full double precision and the vanishing-viscosity curriculum}
\label{sssec:1ddam_refinement}

Carrying the whole training in FP64 and adding the vanishing-viscosity curriculum, while keeping PirateNet with PI-init, brings the error to $L^2_u = 6.96\%$ and $L^2_h = 1.19\%$ (Table~\ref{tab:1ddam_refinement}), about $10\%$ below the baseline on both fields ($7.74\% \to 6.96\%$; $1.33\% \to 1.19\%$) at the same Adam budget and without BGSS. Since FP64 and the curriculum are introduced together, this gain is not attributed to either one separately. This FP64 configuration is called the \emph{refined configuration} below; unless stated otherwise, the results use the non-conservative formulation with four S2S windows, as in the baseline.

The curriculum lowers the artificial viscosity from a start value $\nu_{\text{start}} = 10^{-2}$ down to a floor $\nu_{\text{end}} = 10^{-4}$, applied uniformly in space and identically on all four windows. No per-window floor is used here, since the shock is present at constant amplitude in every window. 

\begin{table}[H]
    \centering
    \setlength{\tabcolsep}{8pt}
    \begin{tabular}{l c c c}
        \hline
        Configuration & $L^2_h$ (\%) & $L^2_u$ (\%) & Adam budget \\
        \hline
        Baseline \cite{mullins_benchmarking_2026} & 1.33 & 7.74 & 100k $\times$ 4 \\
        \textbf{Refined configuration} & \textbf{1.19} & \textbf{6.96} & \textbf{100k $\times$ 4} \\
        \hline
    \end{tabular}
    \caption{1D dam break: refined configuration (full double precision and vanishing-viscosity curriculum) compared with the baseline, at the same Adam budget and without BGSS. Baseline values from \cite{mullins_benchmarking_2026}.}
    \label{tab:1ddam_refinement}
\end{table}

The final L-BFGS refinement increases the error on this problem. Since the shock is present from $t=0^+$, the strong-form residual is undefined at the front throughout training, and the quasi-Newton phase lowers the loss by smoothing the shock, which increases $L^2_u$ by about three percentage points. L-BFGS is therefore disabled, and the Adam phase is run to full learning-rate decay.

The refined configuration keeps PirateNet and PI-init, although a one-at-a-time study ranks both unfavorably in isolation \cite{mullins_benchmarking_2026}. PI-init fits the initial condition, which matters more on the first one-second S2S window than over a four-second mono-domain, and PirateNet was found beneficial only in combination with the curriculum. These choices were therefore made with dedicated runs rather than from the one-at-a-time study.

\begin{figure}[H]
    \centering
    \includegraphics[width=0.9\linewidth]{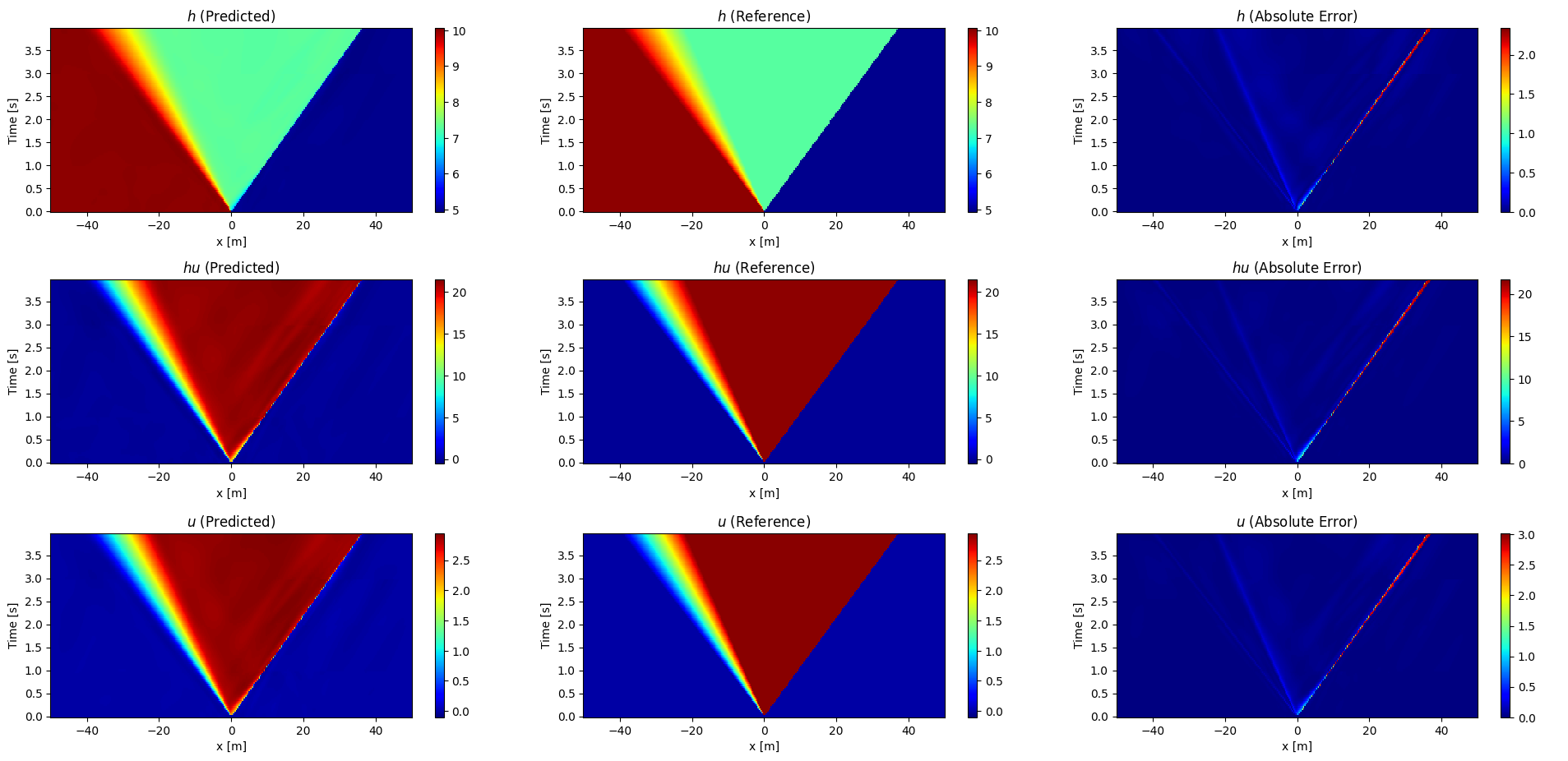}
    \caption{1D dam break: spatio-temporal maps of $h$, $hu$ and $u$, prediction (left), analytical reference (center), absolute error (right). The error is confined to the shock trajectory, with a much fainter trace on the rarefaction tail; the rest of the domain is reproduced at noise level.}
    \label{fig:1ddam_spacetime}
\end{figure}

The predicted and reference fields are visually indistinguishable for $h$, $hu$ and $u$: the absolute-error map is at noise level everywhere except along a thin line following the shock trajectory in the $(x,t)$ plane, with a fainter trace on the rarefaction tail (Figure~\ref{fig:1ddam_spacetime}). The shock-oriented metrics quantify the front resolution: the range-normalized velocity error \eqref{eq:rms_range} is $\mathrm{RMS/range}(u) = 3.95\%$, against $L^2_u = 6.96\%$; the total-variation error \eqref{eq:dtv} on $h$ is $\Delta\mathrm{TV}/\mathrm{TV} = 9.7\%$; the overshoot ratio is $\mathrm{OS/range} = 1.5\%$; and the front lag is $0.21\%$ of the domain width, about one evaluation cell.

The absolute errors on $u$ and $h$ are given in Table~\ref{tab:1ddam_abs}. Normalized by the characteristic scales $U^*$ and $H^*$, the root-mean-square error is about $1.16\%$ for $u$ and $0.93\%$ for $h$.

\begin{table}[H]
    \centering
    \setlength{\tabcolsep}{10pt}
    \begin{tabular}{l c c c}
        \hline
        Field & $\|f_{\mathrm{ref}}\|_2$ & RMSE & Relative $L^2$ (\%) \\
        \hline
        $u$  & $371.0$ & $0.115$ m/s          & $6.96$ \\
        $h$  & $1736$  & $0.093$ m            & $1.19$ \\
        $hu$ & $2720$  & $0.897$ m$^2$/s      & $7.38$ \\
        \hline
    \end{tabular}
    \caption{1D dam break, refined configuration: reference norm, root-mean-square error in physical units and relative $L^2$ error on the complete space--time field.}
    \label{tab:1ddam_abs}
\end{table}

\begin{figure}[H]
    \centering
    \includegraphics[width=\linewidth]{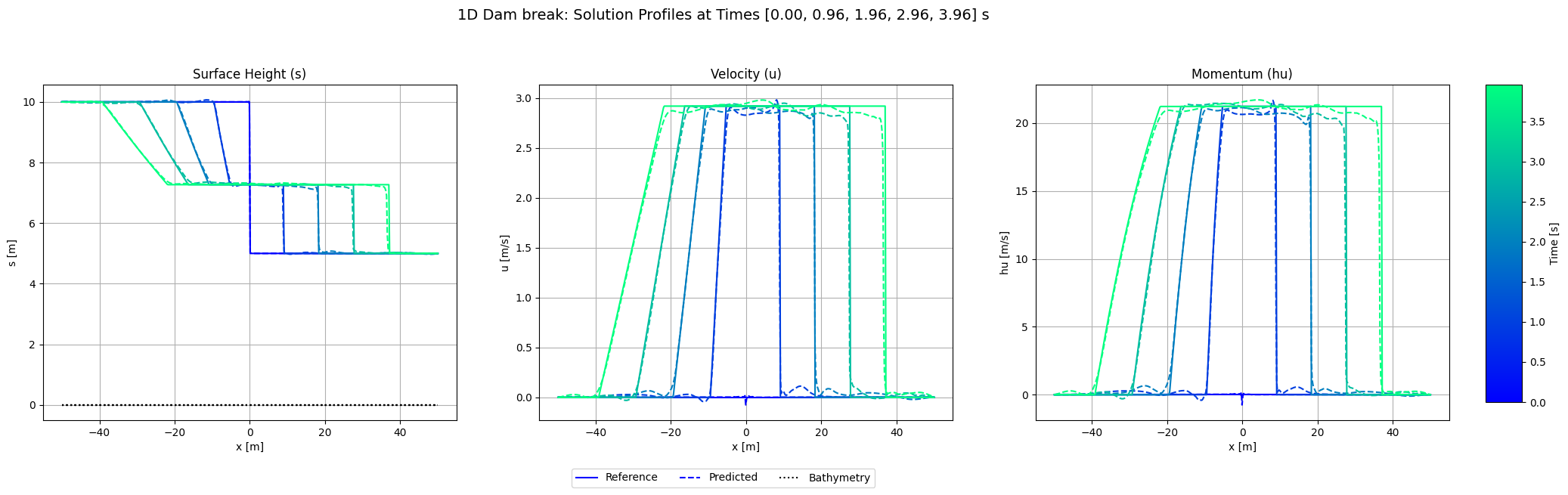}
    \caption{1D dam break, refined configuration: solution profiles at $t = 0.00, 0.96, 1.96, 2.96, 3.96$~s for the surface height $s$, velocity $u$ and momentum $hu$. Solid lines: analytical reference; dashed lines: PINN prediction; dotted lines: bathymetry. The front is reproduced with only slight rounding at every instant, consistent with $L^2_u = 6.96\%$.}
    \label{fig:1ddam_timeslices_retained}
\end{figure}

Figure~\ref{fig:1ddam_timeslices_retained} shows the solution profiles at five instants. Predicted and reference curves are visually superposed for $s$, $u$ and $hu$ throughout the rarefaction and the intermediate state behind the shock; the only visible departure is a slight rounding of the front, consistent with a front lag of about one evaluation cell.

\subsubsection{BGSS, formulation and viscosity type}
\label{sssec:1ddam_plateau}

Three modifications of the refined configuration are tested in turn: BGSS, the formulation of the governing equations, and the type of artificial viscosity.

Applied on top of the refined configuration, BGSS leaves the global $L^2$ error almost unchanged ($6.96\% \to 7.04\%$), while $\mathrm{MAPE}_{\mathrm{mass}}$ decreases by about $40\%$ and the wave-speed errors decrease slightly. BGSS reduces the error accumulated across window junctions, whereas the dominant error here is located at the shock and is present in every window from $t = 0^+$; the four windows reach similar errors of about $7\%$.

The two formulations are then compared directly. Writing the solver in the conserved variables of Eq.~\eqref{eq:swe_cons_adim} is safe here, since the wet downstream region keeps the depth bounded away from zero. Neither formulation is better on every metric (Table~\ref{tab:1ddam_formulation_metrics}): the conservative formulation lowers the mass error ($0.0131\% \to 0.0077\%$) and resolves the front slightly better ($\Delta\mathrm{TV}/\mathrm{TV}$ on $h$: $9.69\% \to 7.55\%$; overshoot: $1.49\% \to 0.65\%$), while the non-conservative formulation gives lower values on every $L^2$ norm ($L^2_u$: $6.96\%$ against $8.66\%$) and similar wave-speed errors.

In both formulations, the strong-form residual is undefined at the jump, and the discontinuity cannot be represented exactly by a $C^\infty$ network. Traveling waves of the regularized conservative system move at the Rankine--Hugoniot speed, but nothing forces the PINN to recover them.

\begin{table}[H]
    \centering
    \setlength{\tabcolsep}{7pt}
    \begin{tabular}{lcc}
        \hline
        Metric & Non-conservative $(h,u)$ & Conservative $(h,hu)$ \\
        \hline
        $L^2_u$ (\%) & \textbf{6.96} & 8.66 \\
        $L^2_h$ (\%) & \textbf{1.19} & 1.33 \\
        $L^2_{hu}$ (\%) & \textbf{7.38} & 7.78 \\
        $\Delta\mathrm{TV}/\mathrm{TV}$ on $h$ (\%) & 9.69 & \textbf{7.55} \\
        $\mathrm{OS/range}$ on $h$ (\%) & 1.49 & \textbf{0.65} \\
        MAE $\lambda_+$ (m\,s$^{-1}$) & 0.0395 & \textbf{0.0392} \\
        MAE $\lambda_-$ (m\,s$^{-1}$) & \textbf{0.0321} & 0.0378 \\
        $\mathrm{MAPE}_{\mathrm{mass}}$ (\%) & 0.0131 & \textbf{0.0077} \\
        \hline
    \end{tabular}
    \caption{Non-conservative versus conservative formulation, refined configuration, complete field. Best values in bold.}
    \label{tab:1ddam_formulation_metrics}
\end{table}

The other configuration parameters do not reduce the error either (Table~\ref{tab:1ddam_plateau}), as long as training remains stable; the limits of stable training are examined in Section~\ref{sssec:1ddam_robustness}. Doubling the number of S2S windows ($4 \to 8$) or retuning separately the Fourier scale $\sigma_F$ or the floor $\nu_{\text{end}}$ does not reduce the error. Changing both together ($\sigma_F = 1.5$, $\nu_{\text{end}} = 5\times10^{-5}$) increases it to $L^2_u = 7.84\%$.

\begin{table}[H]
    \centering
    \small
    \setlength{\tabcolsep}{6pt}
    \begin{tabular}{l l c c}
        \hline
        Test & Change vs.\ refined configuration & $L^2_h$ (\%) & $L^2_u$ (\%) \\
        \hline
        Refined configuration & --- & \textbf{1.19} & \textbf{6.96} \\
        BGSS & one re-sweep & 1.20 & 7.04 \\
        Joint retuning & $\sigma_F = 1.5$ \emph{and} $\nu_{\text{end}} = 5\times10^{-5}$ & 1.35 & 7.84 \\
        Conservative formulation & outputs $(h,hu)$ & 1.33 & 8.66 \\
        \hline
    \end{tabular}
    \caption{1D dam break: sensitivity of the refined configuration to configuration parameters (complete field). BGSS leaves $L^2$ almost unchanged but lowers the mass and wave-speed errors; the conservative formulation lowers the mass error and raises $L^2_u$. The effect of collocation density, depth and viscosity type is examined in Table~\ref{tab:1ddam_synthesis}.}
    \label{tab:1ddam_plateau}
\end{table}

With an otherwise identical configuration, PirateNet networks with one, two, four and eight residual blocks give $L^2_u = 5.81\%$, $12.26\%$, $7.23\%$ and $6.96\%$, respectively, with the vanishing-viscosity curriculum and no monotonic trend. A one-block network already gives the lowest error, so additional depth does not reduce the error at the front. Section~\ref{sssec:1ddam_robustness} revisits depth on a grid of collocation densities and sweeps and shows that the high two-block value is reproducible.

The shock-capturing viscosity of Section~\ref{sssec:shockcap1d_method} (Eq.~\eqref{eq:compvisc}), which confines the dissipation to the shock, was also tested in place of the curriculum. Varying the coefficient $\alpha$ at one-block depth, $L^2_u$ follows a shallow U-shape with a minimum near $\alpha = 0.8$, the value used below, which stays above the curriculum value at the same depth, while the mass error increases away from the smallest $\alpha$ tested. With the non-conservative formulation, the shock-capturing viscosity therefore does not lower $L^2_u$; combined with the conservative formulation, it does (Section~\ref{sssec:1ddam_breakthrough}).

\subsubsection{Robustness across depth, collocation density, formulation, and viscosity type}
\label{sssec:1ddam_robustness}

The checks above (BGSS, network depth, shock-capturing coefficient) were each varied individually, with a single seed and a single collocation density. To test whether these results depend on the hyperparameters, network depth ($L \in \{1,2,3\}$ PirateNet residual blocks), collocation density ($N_1$: baseline batch of $2048$ collocation points per iteration; $N_2$: doubled batch of $4096$ points) and up to two BGSS re-sweeps (sweep~0: S2S pass; sweeps~1--2: re-sweeps) are varied jointly for each of the four combinations of formulation (non-conservative or conservative) and viscosity type (vanishing-viscosity curriculum or shock-capturing viscosity with $\alpha = 0.8$). All other settings are those of the refined configuration.

Three of the four formulation--viscosity combinations show a reproducible instability for one configuration of this grid. The conservative formulation combined with the shock-capturing viscosity is the only combination without such a failure, and it gives the lowest errors (Table~\ref{tab:1ddam_synthesis}). The three other combinations are reviewed briefly below, with their per-sweep errors and shock-oriented metrics in \ref{app:shock_metrics}; the conservative shock-capturing combination is then examined in detail.

\begin{table}[H]
    \centering
    \small
    \setlength{\tabcolsep}{6pt}
    \begin{tabular}{>{\raggedright\arraybackslash}p{0.15\linewidth} >{\raggedright\arraybackslash}p{0.16\linewidth} >{\raggedright\arraybackslash}p{0.18\linewidth} >{\raggedright\arraybackslash}p{0.36\linewidth}}
        \hline
        Formulation & Viscosity type & $L^2_u$ range at sweep~0 (\%) & Reproducible instability (configuration and behavior) \\
        \hline
        Non-conservative & Curriculum & 5.81--9.68 (excl.\ $L_2$) & $L_2$: $11.25$--$12.26\%$, reproducible, no divergence \\
        Non-conservative & Shock-capturing & 8.2--8.9 (excl.\ $L_1N_2$) & $L_1N_2$: $46.8\% \to 67.2\%$, worsens with re-sweeps \\
        Conservative & Curriculum & 4.89--7.92 (excl.\ $L_2N_2$) & $L_2N_2$: $\approx 66\%$, persistent, mis-phased front \\
        Conservative & Shock-capturing & \textbf{2.38--4.36} & \textbf{none observed} \\
        \hline
    \end{tabular}
    \caption{Summary of the depth$\times$collocation$\times$sweep study for the four formulation--viscosity combinations. Three of the four combinations show a reproducible instability for one configuration of the grid. The conservative formulation combined with the shock-capturing viscosity is the only combination without such a failure on the grid tested, and it gives the lowest errors.}
    \label{tab:1ddam_synthesis}
\end{table}

With the non-conservative formulation, the vanishing-viscosity curriculum gives its lowest error at one-block depth ($L_1N_1$, $L^2_u = 5.81\%$), the value reported above. This result is not stable under re-sweeps ($5.81\% \to 7.48\% \to 10.47\%$). At two-block depth, $L^2_u$ stays between $11.25\%$ and $12.26\%$ for both collocation densities and all three sweeps.

With the shock-capturing viscosity and the non-conservative formulation, five of the six configurations give $L^2_u$ between $8.2\%$ and $8.9\%$, varying by less than $0.15$~pt across sweeps. The exception, $L_1N_2$, fails to resolve the shock, and its error increases over the re-sweeps ($46.8\% \to 67.2\%$).

With the vanishing-viscosity curriculum and the conservative formulation, five configurations are stable and, apart from $L_1N_1$, more accurate than with the non-conservative formulation ($4.89$--$7.92\%$ against $5.81$--$12.26\%$ at sweep~0). The sixth, $L_2N_2$, gives $L^2_u \approx 66\%$ at every sweep. Its front lag reaches $30.7\%$ of the domain width with near-zero overshoot on $hu$ and $u$, which indicates a misplaced front rather than an oscillatory divergence.

Each of these three combinations is accurate on five of the six configurations and fails reproducibly on one, which depends on the formulation and the viscosity type.

\label{sssec:1ddam_breakthrough}
The conservative formulation and the shock-capturing viscosity were tested separately above. Combining them requires a depth-weighted coefficient. As noted in Section~\ref{sssec:shockcap1d_method}, the coefficient $\nu_{\mathrm{art}}$ of Eq.~\eqref{eq:compvisc} plays the role of a kinematic viscosity, appropriate for the non-conservative residual written in $u$, whereas the conservative residual written in $hu$ requires the depth-weighted coefficient $h\nu_{\mathrm{art}}$. The diffusive term is therefore written $\partial_{x}(h\nu_{\mathrm{art}}\,\partial_{x}u)$ in the conservative formulation.

Table~\ref{tab:1ddam_breakthrough} compares the two formulations with the same depth (one block), $\alpha$, budget and sweep, so that the formulation is the only variable. The conservative formulation divides the three $L^2$ errors by $2.7$--$2.8$ ($L^2_u$: $8.33\% \to 3.09\%$; $L^2_h$: $1.44\% \to 0.53\%$; $L^2_{hu}$: $8.59\% \to 3.07\%$), the lowest one-block error on this benchmark, below the eight-block refined configuration ($6.96\%$) and the one-block curriculum result ($5.81\%$). The range-normalized and depth-weighted velocity errors decrease, and the front lag shortens ($0.303\% \to 0.128\%$); the total-variation and overshoot metrics increase, consistent with a sharper front that occasionally exceeds the reference envelope.

\begin{table}[H]
    \centering
    \setlength{\tabcolsep}{7pt}
    \begin{tabular}{lcc}
        \hline
        Metric & Shock-capturing, non-conservative & Shock-capturing, conservative \\
        \hline
        $L^2_h$ (\%) & 1.44 & \textbf{0.53} \\
        $L^2_{hu}$ (\%) & 8.59 & \textbf{3.07} \\
        $L^2_u$ (\%) & 8.33 & \textbf{3.09} \\
        $\mathrm{RMS/range}(u)$ (\%) & 4.74 & \textbf{2.64} \\
        $\varepsilon_u^h$ (\%) & 8.31 & \textbf{4.59} \\
        Front lag (\%) & 0.303 & \textbf{0.128} \\
        $\Delta\mathrm{TV}/\mathrm{TV}$ $h$/$hu$/$u$ (\%) & \textbf{5.59}/\textbf{4.83}/\textbf{4.34} & 12.75/11.08/13.03 \\
        $\mathrm{OS/range}$ $h$/$hu$/$u$ (\%) & \textbf{1.53}/\textbf{3.17}/\textbf{2.10} & 1.88/4.00/4.94 \\
        \hline
    \end{tabular}
    \caption{Shock-capturing viscosity with the non-conservative and conservative (depth-weighted) formulations, at the same depth (one block), $\alpha = 0.8$, budget and sweep (sweep~0, $N_1$), complete fields. Best values in bold.}
    \label{tab:1ddam_breakthrough}
\end{table}

\begin{figure}[H]
    \centering
    \includegraphics[width=\linewidth]{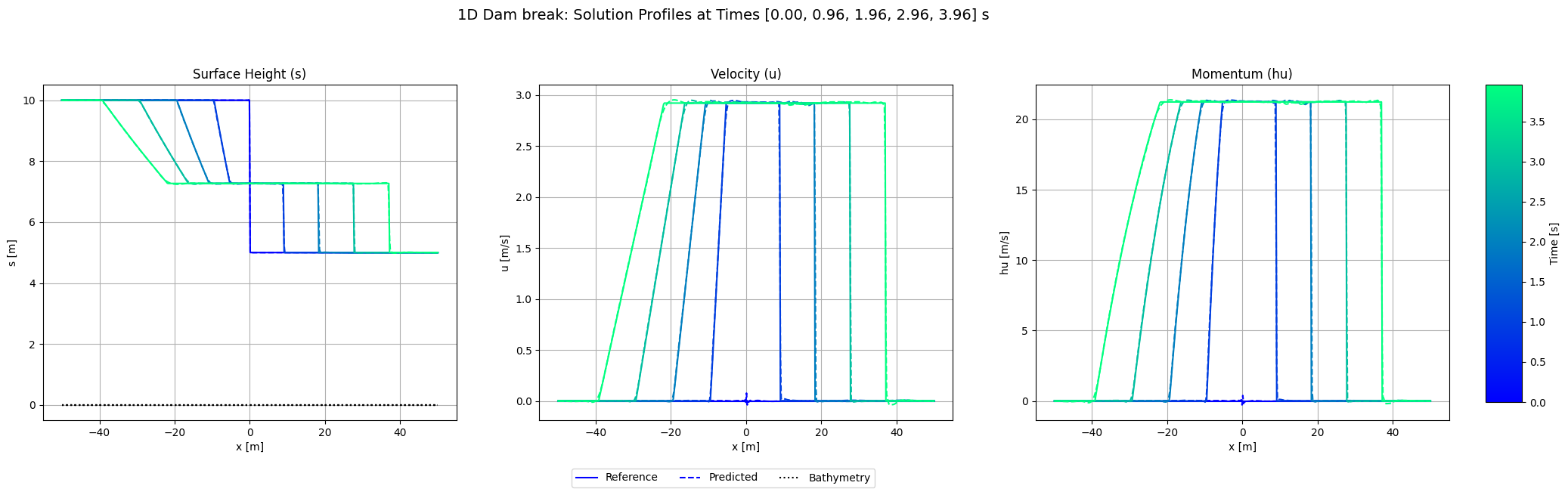}
    \caption{1D dam break, conservative formulation with the depth-weighted shock-capturing viscosity (one-block PirateNet, $\alpha = 0.8$): solution profiles at $t = 0.00, 0.96, 1.96, 2.96, 3.96$~s. Same legend as Figure~\ref{fig:1ddam_timeslices_retained}. The front is sharper than in the refined configuration (Figure~\ref{fig:1ddam_timeslices_retained}).}
    \label{fig:1ddam_timeslices_breakthrough}
\end{figure}

Figure~\ref{fig:1ddam_timeslices_breakthrough} shows the solution profiles for this combination; the front is visibly sharper at every instant than in the refined configuration of Figure~\ref{fig:1ddam_timeslices_retained}, and the predicted curve tracks the analytical step almost without rounding.

Table~\ref{tab:1ddam_cons_compvisc_sweep} extends this comparison to the depth$\times$collocation$\times$sweep grid used for the other three combinations. At sweep~0, $L^2_u$ ranges from $2.38\%$ to $4.36\%$ over the six configurations, below the $8.2$--$8.9\%$ range of the five stable non-conservative shock-capturing configurations by a factor of $1.9$--$3.7$. $L_1N_2$, which failed with the non-conservative formulation ($46.80\% \to 67.24\%$), gives $3.76\%$. The sensitivity to re-sweeps changes: $L_2N_1$ and $L_2N_2$ vary by less than $0.24$~pt across sweeps, whereas $L_1N_1$ and $L_3N_1$ increase with re-sweeps, as $L_1N_1$ did with the curriculum. The lowest velocity error of the 1D dam-break study is $L^2_u = 2.14\%$ ($L_2N_2$, one re-sweep). At their worst sweep, all configurations remain below the $8.2\%$ minimum of the stable non-conservative shock-capturing configurations (Table~\ref{tab:1ddam_l2_sweep}).

\begin{table}[H]
    \centering
    \setlength{\tabcolsep}{8pt}
    \begin{tabular}{cc|ccc}
        \hline
        Configuration & Sweep & $L^2_u$ (\%) & $L^2_h$ (\%) & $L^2_{hu}$ (\%) \\
        \hline
        \multirow{3}{*}{$L_1N_1$} & 0 & 3.09 & 0.53 & 3.07 \\
         & 1 & 3.88 & 0.73 & 4.22 \\
         & 2 & 4.64 & 0.87 & 5.02 \\
        \hline
        \multirow{3}{*}{$L_1N_2$} & 0 & 3.76 & 0.60 & 3.48 \\
         & 1 & 5.04 & 0.90 & 5.28 \\
         & 2 & 3.93 & 0.73 & 4.23 \\
        \hline
        \multirow{3}{*}{$L_2N_1$} & 0 & 2.93 & 0.48 & 2.82 \\
         & 1 & 3.06 & 0.48 & 2.83 \\
         & 2 & 3.03 & 0.48 & 2.83 \\
        \hline
        \multirow{3}{*}{$L_2N_2$} & 0 & 2.38 & 0.37 & 2.16 \\
         & 1 & \textbf{2.14} & \textbf{0.36} & \textbf{2.08} \\
         & 2 & 2.23 & \textbf{0.36} & \textbf{2.08} \\
        \hline
        \multirow{3}{*}{$L_3N_1$} & 0 & 4.36 & 0.81 & 4.70 \\
         & 1 & 5.85 & 1.06 & 6.19 \\
         & 2 & 6.10 & 1.09 & 6.42 \\
        \hline
        \multirow{3}{*}{$L_3N_2$} & 0 & 2.77 & 0.42 & 2.47 \\
         & 1 & 2.63 & 0.39 & 2.34 \\
         & 2 & 2.50 & 0.38 & 2.24 \\
        \hline
    \end{tabular}
    \caption{Shock-capturing viscosity ($\alpha = 0.8$) with the conservative formulation: complete-field relative $L^2$ error for each network depth and collocation density, over two re-sweeps. Every configuration stays below the $8.2$--$8.9\%$ range of the stable non-conservative shock-capturing configurations (Table~\ref{tab:1ddam_l2_sweep}). Best values in bold.}
    \label{tab:1ddam_cons_compvisc_sweep}
\end{table}

\begin{figure}[H]
    \centering
    \begin{subfigure}{\linewidth}
        \centering
        \includegraphics[width=0.75\linewidth]{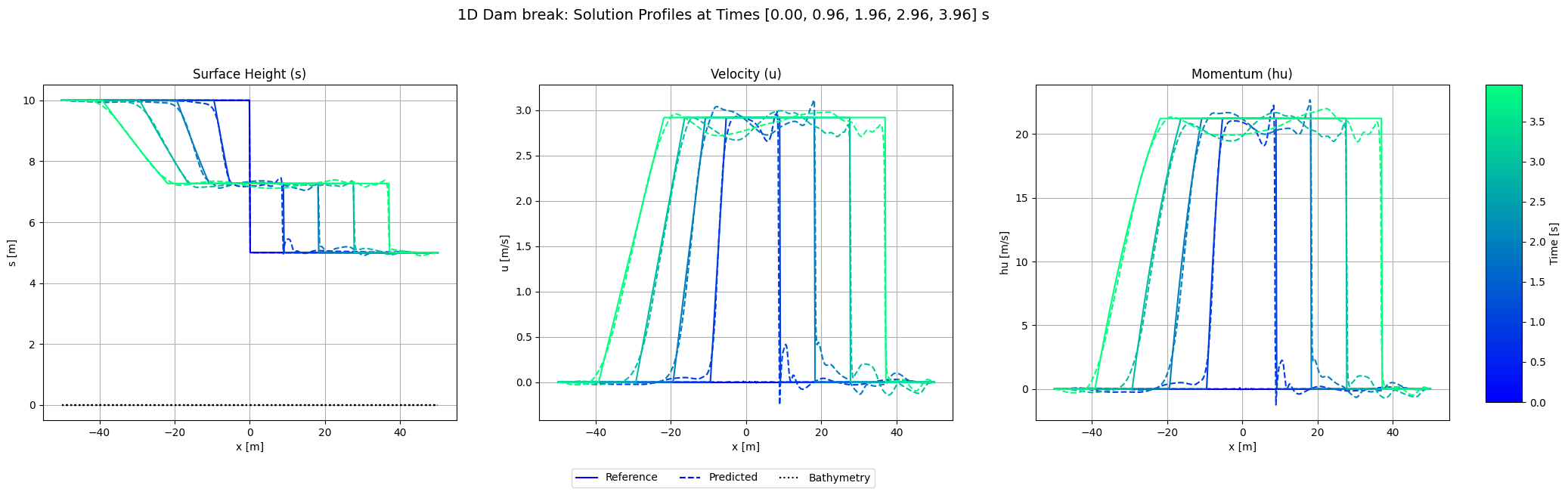}
        \caption{Vanishing-viscosity curriculum, non-conservative, $L_3N_2$}
    \end{subfigure}

    \begin{subfigure}{\linewidth}
        \centering
        \includegraphics[width=0.75\linewidth]{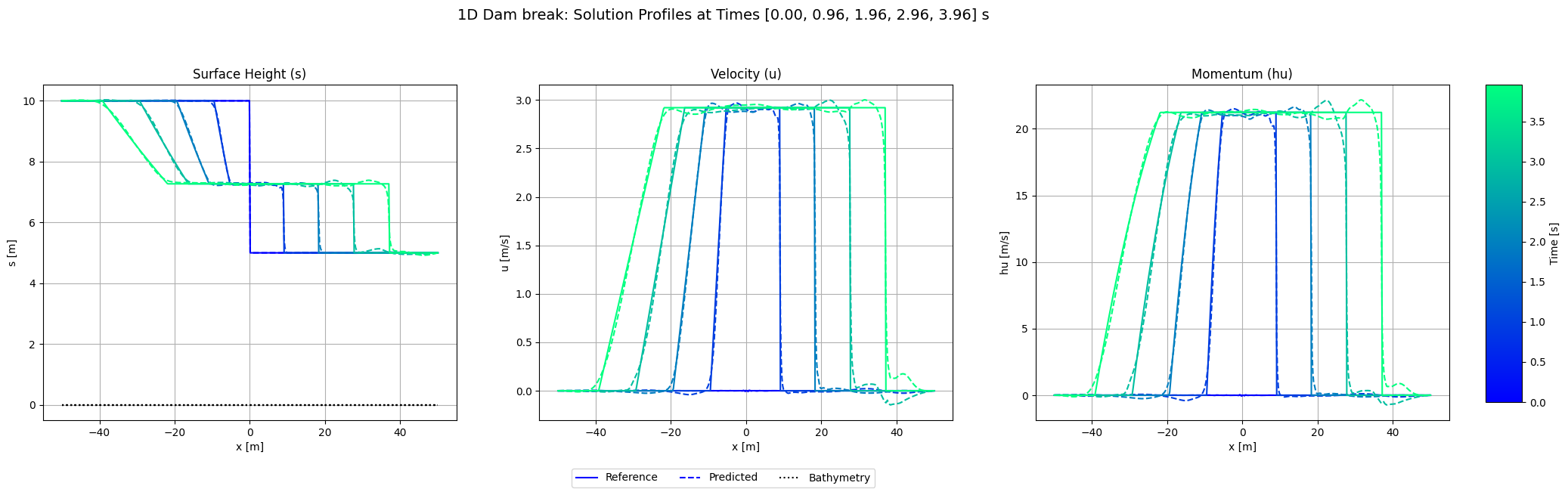}
        \caption{Vanishing-viscosity curriculum, conservative, $L_1N_2$}
    \end{subfigure}

    \begin{subfigure}{\linewidth}
        \centering
        \includegraphics[width=0.75\linewidth]{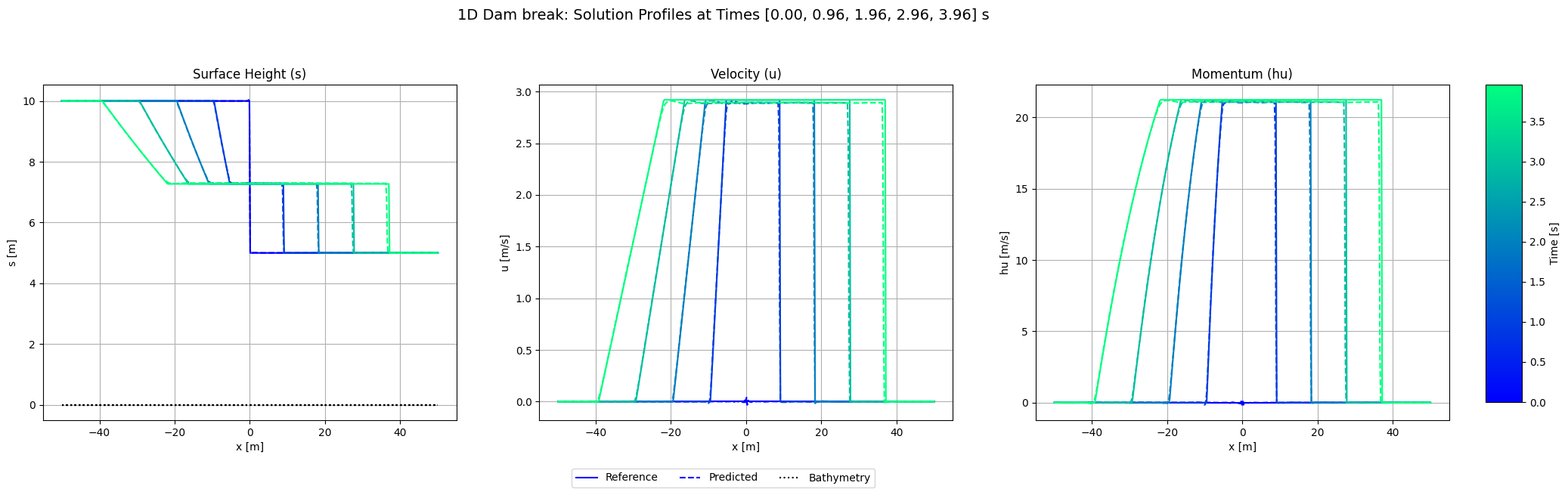}
        \caption{Shock-capturing viscosity, non-conservative, $L_2N_1$}
    \end{subfigure}

    \begin{subfigure}{\linewidth}
        \centering
        \includegraphics[width=0.75\linewidth]{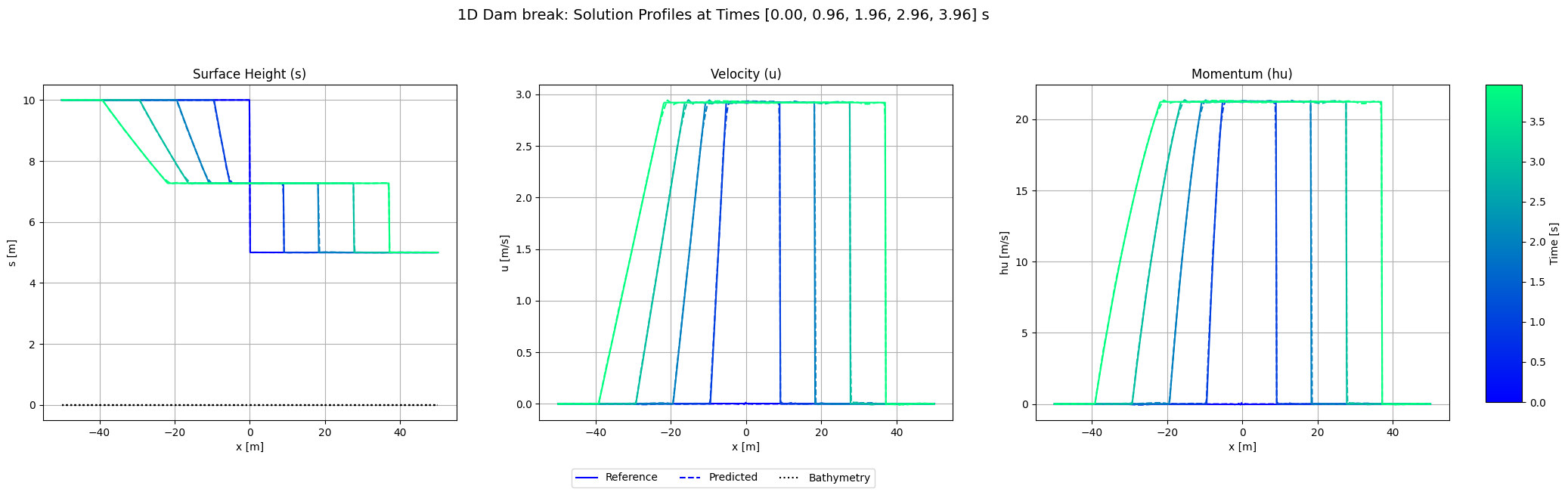}
        \caption{Shock-capturing viscosity, conservative, $L_2N_2$}
    \end{subfigure}

    \caption{1D dam break: solution profiles at $t = 0.00, 0.96, 1.96, 2.96, 3.96$~s for one stable configuration of each of the four formulation--viscosity combinations. Same legend as Figure~\ref{fig:1ddam_timeslices_retained}. The conservative shock-capturing combination (panel d) gives the lowest $L^2_u$.}
    \label{fig:1ddam_timeslices_grid}
\end{figure}

Figure~\ref{fig:1ddam_timeslices_grid} shows the solution profiles of one stable configuration of each of the four combinations.

On this benchmark with an analytical reference, no single modification (BGSS, formulation, network depth, collocation density or viscosity type) reduces the error localized at the shock. Combining the conservative formulation with the depth-weighted shock-capturing viscosity reduces $L^2_u$ from $6.96\%$ (refined configuration) to $2.14\%$ and removes the instabilities of the other three combinations.

\subsection{2D radial dam break}
\label{sec:2d_dam}

The third benchmark is the 2D radial dam break \cite{alcrudo_high-resolution_1993}. Relative to the 1D cases, the system comprises three equations instead of two, a cross-derivative flux couples the two momentum components, and the discontinuity is a circle whose front expands outward in time. This benchmark tests whether the error localized at the shock persists for a curved front, and whether the combination of conservative formulation and shock-capturing viscosity that reduced it in 1D (Section~\ref{sssec:1ddam_breakthrough}) transfers to two dimensions.

The computational domain is the square $[0,40]\times[0,40]~\mathrm{m}^2$ with $t \in [0,4]~\mathrm{s}$ and $g = 9.81~\mathrm{m\,s^{-2}}$. A cylindrical dam of radius $r_0 = 2.5~\mathrm{m}$, centered at $(x_c,y_c) = (20,20)~\mathrm{m}$, separates two regions of still water. The characteristic scales are $L^* = 40$~m, $H^* = 2.5$~m and $U^* = 5~\mathrm{m\,s^{-1}}$, hence $\mathrm{Fr} \approx 1.01$. The initial conditions are
\[
h(x,y,0) =
\begin{cases}
2.5~\mathrm{m}, & (x-x_c)^2 + (y-y_c)^2 \leq r_0^2, \\
1.0~\mathrm{m}, & \text{otherwise,}
\end{cases}
\qquad
u(x,y,0) = v(x,y,0) = 0.
\]
At $t = 0$ the dam is removed instantaneously, producing an outward-propagating circular shock and an inward-propagating circular rarefaction that collapses at the axis near $t \simeq 1.4~\mathrm{s}$ and rebounds. The domain is entirely wet, so the depth division of the conservative formulation is never singular. The initial discontinuity is a circle, so the length of the front, and the share of collocation points close to it, grow as the bore expands.

\subsubsection{Baseline configuration}
\label{sssec:2ddam_ref}

The baseline follows prior results \cite{mullins_reseaux_2025, mullins_benchmarking_2026}: a PirateNet with random Fourier features, RWF, causal training, gradient-norm balancing and PI-init, trained in single precision. This published configuration gives $L^2_h = 2.2\%$, $L^2_u = 25.4\%$ and $L^2_v = 25.9\%$ \cite{mullins_reseaux_2025}. By radial symmetry, the two velocity components carry similar errors, and only the $x$-component is reported.

The initial condition is discontinuous along a circle, so PI-init cannot fit the cylindrical step and leaves a depth error at $t = 0$, before any training.

\subsubsection{Axisymmetric reference solution}
\label{sssec:2ddam_reference}

The published results are measured against the finite-volume solver \textit{CuteFlow} \cite{loukili_numerical_2007, zokagoa_modeling_2010, delmas_implementation_2020}, computed on a 93k-element unstructured mesh and interpolated linearly onto a uniform $101\times101$ grid \cite{mullins_reseaux_2025}. An unstructured 2D mesh is not rotationally symmetric, so its connectivity near the center breaks the axisymmetry of the exact solution.

The axisymmetric problem is 1D in the radial coordinate, so a fine 1D mesh gives an accurate reference at low cost. It is computed with a well-balanced finite-volume scheme (HLL flux, MUSCL reconstruction with the minmod limiter, two-stage SSP Runge--Kutta, and Kurganov--Petrova desingularization) on $N = 6000$ radial cells. The scheme preserves the lake-at-rest state and conserves mass to $10^{-15}$; it attains first order in $L^1$ and one half in $L^2$ at the shock, and second order on a smooth solution. The solid lines of figures~\ref{fig:2ddam_alpha_effect} and \ref{fig:2ddam_cont} show the resulting reference diametral profiles of depth, radial velocity and discharge at $t=[0.00,0.96,1.96,2.96,3.96]$ seconds.

The errors below are measured against this radial reference. For the global metrics (relative $L^2$, $\mathrm{RMS/range}$, $\varepsilon_u^h$, $\Delta\mathrm{TV/TV}$ and $\mathrm{OS/range}$), the radial reference is mapped onto the Cartesian evaluation grid and compared with the 2D PINN fields at every instant, so that departures from axisymmetry are included; $u$ and $v$ are compared with the projections of the reference radial velocity on $x$ and $y$. The pointwise diagnostics use the azimuthal averages of the PINN fields on radial bins of about $0.4$~m, the radial velocity being $u_r = \big(u\,(x-x_c) + v\,(y-y_c)\big)/r$: the depth at the axis is the value of the first bin, the front radius is the largest radius at which $h$ exceeds the far-field depth by $1\%$, and the shock thickness obtained from the network output is $\delta_{\mathrm{obt}} = \Delta u_r / \max|\partial_r u_r|$ within $3$~m of the front. The front radius is therefore resolved to about one bin.

\subsubsection{Results}
\label{sssec:2ddam_results}

\begin{figure}[H]
    \centering
    \includegraphics[width=\linewidth]{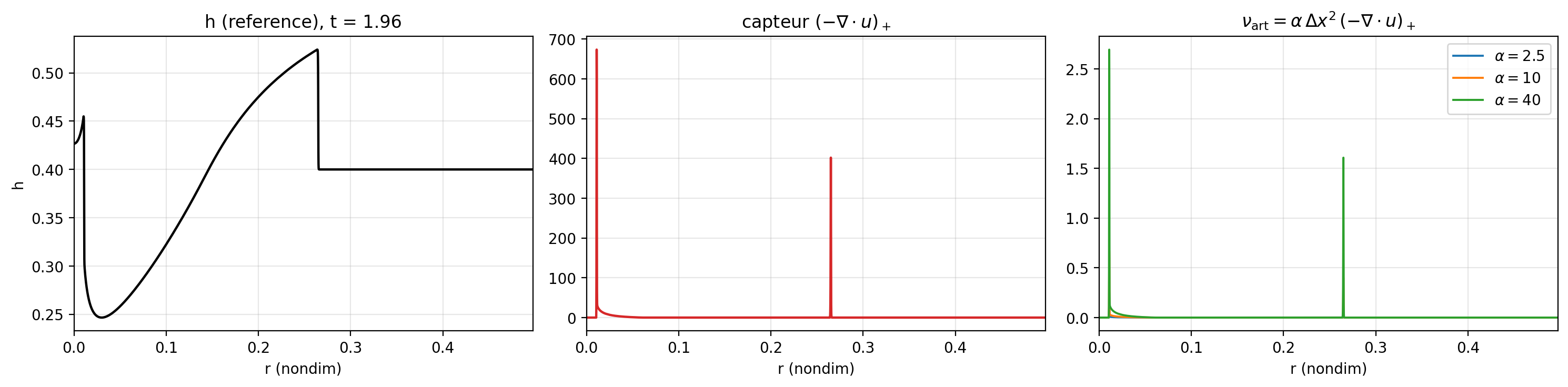}
    \caption{Shock-capturing viscosity evaluated on the reference at $t = 1.96$~s (non-dimensional variables): depth $h$, sensor $(-\nabla\!\cdot\mathbf{u})_+$ where the dissipation activates, and artificial viscosity $\nu_{\mathrm{art}} = \alpha\,\Delta x^2 (-\nabla\!\cdot\mathbf{u})_+$ for three values of $\alpha$. The dissipation localizes at the front and at the axis; its amplitude scales with $\alpha$. The near-axis peak comes from the $u_r/r$ term of the divergence.}
    \label{fig:2ddam_sensor}
\end{figure}

The 1D study identified the conservative formulation combined with the shock-capturing viscosity as the combination with the lowest error (Section~\ref{sssec:1ddam_breakthrough}). This combination is applied to the radial problem through its 2D generalization (Section~\ref{sssec:shockcap2d_method}), either with a fixed coefficient $\alpha$ or with the shock-thickness continuation. The network is a one-block PirateNet trained with four S2S windows, without L-BFGS (Table~\ref{tab:hp_refined}). With $C = \alpha\,\Delta x^{*2} = \delta^2/8$ and $\Delta x^* = 0.01$, the coefficients $\alpha = 2.5$, $10$ and $40$ correspond to target front thicknesses $\delta$ of about $1.8$, $3.6$ and $7.2$~m. Figure~\ref{fig:2ddam_sensor} evaluates the sensor and the resulting artificial viscosity on the reference solution: the dissipation is confined to the front and to the axis, and its amplitude is set by the coefficient.

All the 2D results below use the conservative formulation. As explained in Section~\ref{ssec:metrics}, $L^2_u$ is amplified by the small reference velocity norm; for the velocity, the tables report the range-normalized error~\eqref{eq:rms_range} and the total-variation error instead of $L^2_u$, while $L^2_h$ is kept for the depth. The lowest $L^2_u$ is $16.86\%$ (continuation, sweep~1), against about $30\%$ for the configurations with $\alpha = 10$ (Appendix~\ref{app:2ddam_metrics}).

The coefficient $\alpha$ has the largest effect on this benchmark. Table~\ref{tab:2ddam_alpha} varies $\alpha$ at fixed architecture. Reducing $\alpha$ thins the front ($\delta_{\mathrm{obt}}$ from $1.9$ to $0.83$) and lowers the range-normalized errors on $h$ and $u$, while raising it to $\alpha = 40$ over-diffuses the whole field; the total-variation error on $u$, in contrast, is highest at $\alpha = 0$. The overshoot ratio, measured per instant against the local reference range, grows with $\alpha$, from $8\%$ at $\alpha = 0$ to $55\%$ at $\alpha = 40$: the strong viscosity damps the axis rebound, so the network undershoots the local reference there. The thinnest front obtained, $\delta_{\mathrm{obt}} \approx 0.82$, is well below the front thickness imposed by $\alpha = 10$, so that at this coefficient the front width is set by the viscosity.

\begin{table}[H]
\centering
\small
\caption{2D radial dam break: sensitivity to the coefficient $\alpha$ (sweep~2, radial reference). For the velocity, the range-normalized and total-variation errors are reported instead of $L^2_u$. Reducing $\alpha$ thins the front ($\delta_{\mathrm{obt}}$) and lowers the range-normalized error; the overshoot grows with $\alpha$ as the strong viscosity damps the axis rebound, while $\Delta\mathrm{TV}$ is highest at $\alpha = 0$. The $\alpha = 10$ row is the baseline coefficient; its oscillation metrics are taken from the $\alpha = 10$ runs of \ref{app:2ddam_metrics}.}
\label{tab:2ddam_alpha}
\begin{tabular}{c c c c c}
\hline
$\alpha$ & $\mathrm{RMS/range}(u)$ (\%) & $\Delta\mathrm{TV/TV}(u)$ (\%) & $\delta_{\mathrm{obt}}$ (m) & $\mathrm{OS/range}(h)$ (\%) \\
\hline
$0$   & 0.79 & 3.79 & 0.83 & 8.0 \\
$2.5$ & 0.96 & 1.37 & 1.10 & 18.2 \\
$10$  & 1.27 & 1.41 & 1.90 & 27.1 \\
$40$  & 1.71 & 0.70 & 2.00 & 55.2 \\
\hline
\end{tabular}
\end{table}

The shock-thickness continuation gives the lowest errors (Table~\ref{tab:2ddam_best}). It lowers the front thickness $\delta$ through the stages of Section~\ref{sssec:shockcap2d_method}, from $2\delta_{\max}$ to $\delta_{\min}$, and is reported at its best re-sweep. Starting from a thick front, it reaches the thinnest front observed ($\delta_{\mathrm{obt}} = 0.81$), with a depth error about $20\%$ below the best fixed coefficient ($L^2_h = 1.58\%$ against $2.00\%$ at $\alpha = 0$), and it places the bore within one radial bin of the reference radius ($18.11$~m against $18.07$~m, and $19.71$~m for $\alpha = 10$). Relative to $\alpha = 10$, it nearly halves the depth error ($1.58\%$ against $2.92\%$) and brings the range-normalized velocity error down to $0.73\%$. The front width ($\delta_{\mathrm{obt}}$ from $1.9$ to $0.81$), the front position (error from $1.64$~m to less than one bin) and the axis rebound ($h_{\mathrm{axis}}$ at $t = 1.96$~s from $0.47$~m to $0.87$~m, against $1.067$~m for the reference) improve together.

\begin{table}[H]
\centering
\small
\caption{2D radial dam break: best configurations against the radial reference. For the depth, $L^2_h$ is reported; for the velocity, $L^2_u$ is replaced by the range-normalized error. The continuation (sweep~1) gives the lowest errors and the best front placement and axis depth; adding a fifth S2S window (nw5, sweep~2) does not improve the solution. Reference: $h_{\mathrm{axis}}(1.96) = 1.067$~m, front$(3.96) = 18.07$~m.}
\label{tab:2ddam_best}
\resizebox{\textwidth}{!}{%
\begin{tabular}{l c c c c c c}
\hline
Configuration & $L^2_h$ (\%) & $\mathrm{RMS/range}(h)$ (\%) & $\mathrm{RMS/range}(u)$ (\%) & $\delta_{\mathrm{obt}}$ (m) & $h_{\mathrm{axis}}(1.96)$ (m) & front (m) \\
\hline
Continuation & \textbf{1.58} & \textbf{0.68} & \textbf{0.73} & 0.81 & 0.871 & 18.11 \\
Continuation $+$ nw5          & 1.67 & 0.72 & 0.75 & 0.82 & 0.863 & 19.71 \\
Fixed $\alpha = 0$            & 2.00 & 0.86 & 0.79 & 0.83 & 0.900 & 18.11 \\
Baseline $\alpha = 10$ & 2.92 & 1.25 & 1.27 & 1.90 & 0.469 & 19.71 \\
\hline
\end{tabular}%
}
\end{table}

\begin{figure}[H]
    \centering
    \begin{subfigure}{\linewidth}
        \centering
        \includegraphics[width=\linewidth]{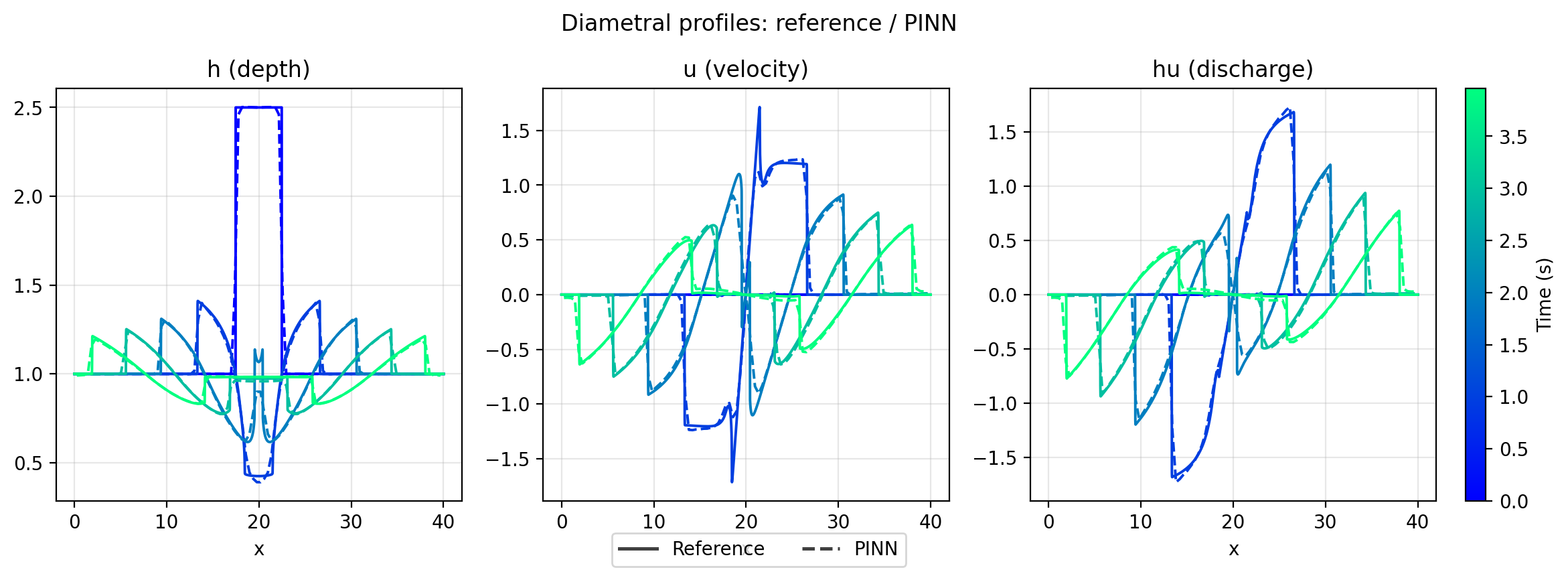}
        \caption{$\alpha = 0$: thin fronts, prediction superposed on the reference.}
    \end{subfigure}\\[0.4em]
    \begin{subfigure}{\linewidth}
        \centering
        \includegraphics[width=\linewidth]{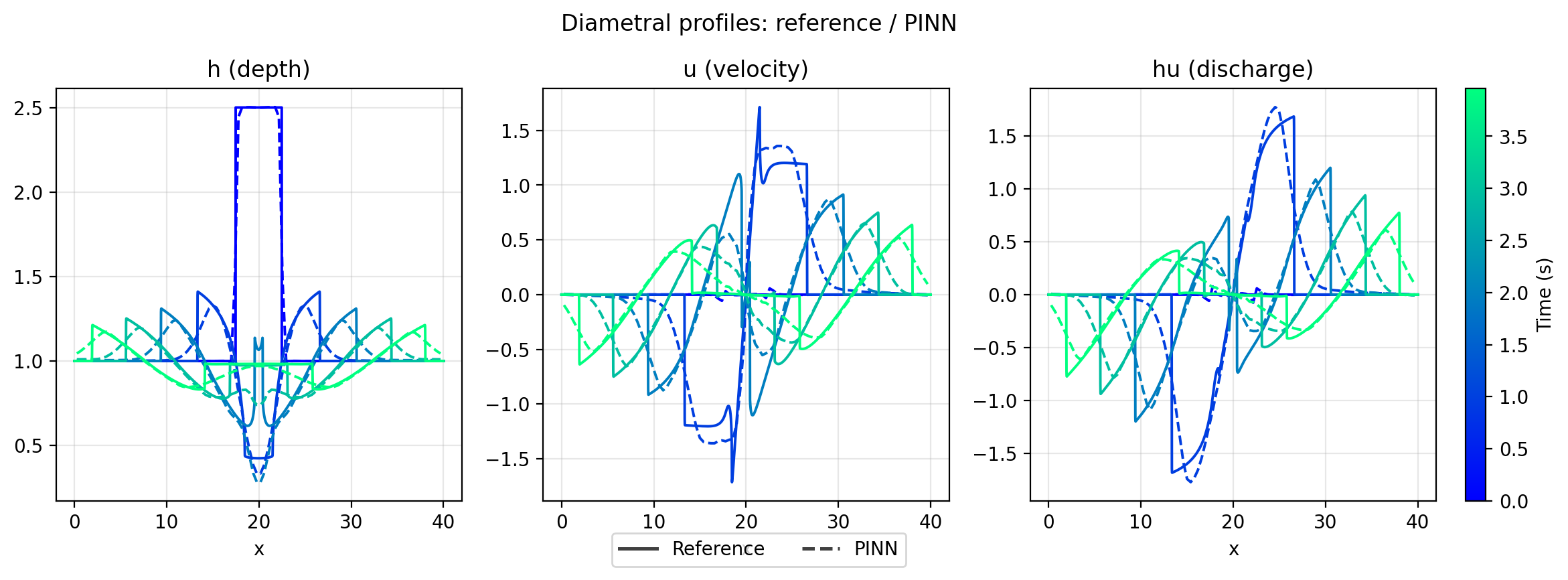}
        \caption{$\alpha = 40$: spread, outward-shifted fronts, clear degradation of $u$ and $hu$.}
    \end{subfigure}
    \caption{2D radial dam break: diametral profiles (solid lines: reference, dashed lines: PINN, color indicates time). The viscosity coefficient controls the front sharpness and placement; the effect is monotone.}
    \label{fig:2ddam_alpha_effect}
\end{figure}

\begin{figure}[H]
    \centering
    \includegraphics[width=0.9\linewidth]{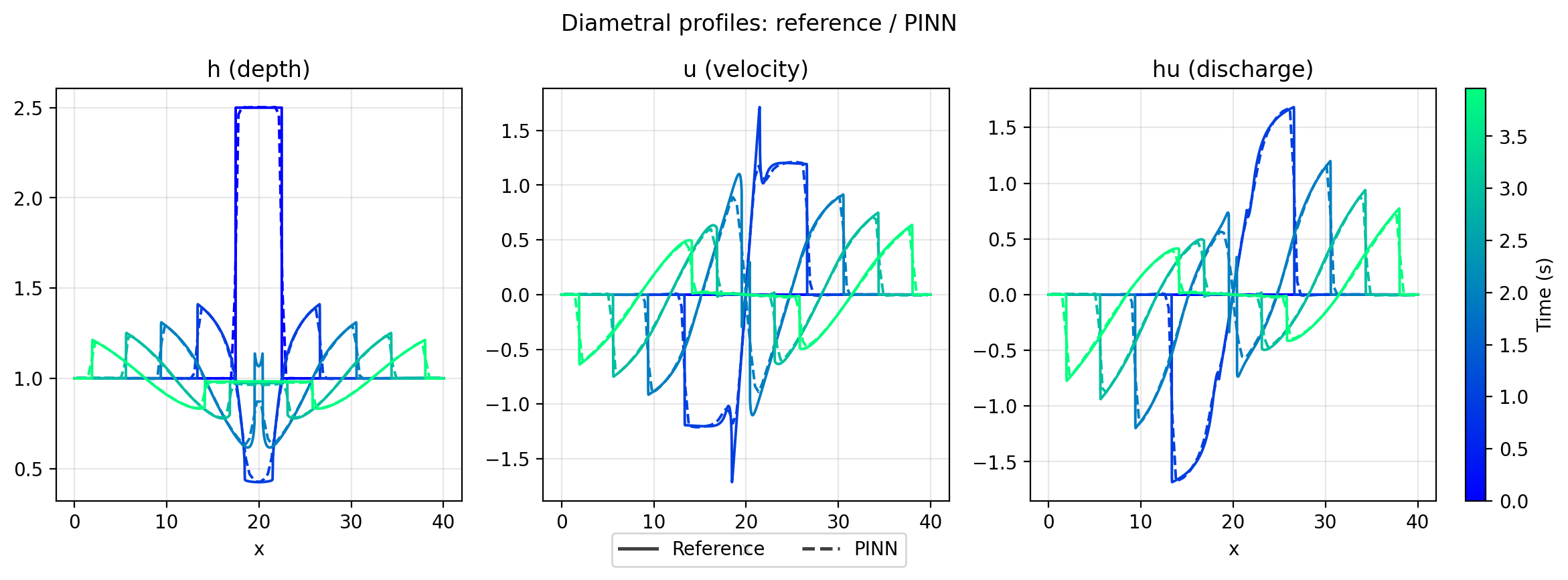}
    \caption{2D radial dam break, shock-thickness continuation (sweep~1): diametral profiles of $h$, $u$ and $hu$. The fronts are thin and correctly placed, and the axis depth is closer to the reference than at $\alpha = 10$.}
    \label{fig:2ddam_cont}
\end{figure}

Figure~\ref{fig:2ddam_alpha_effect} shows the effect of the viscosity directly on the diametral profiles: at $\alpha = 0$ the predicted front is thin and superposed on the reference, whereas at $\alpha = 40$ it is spread and pushed outward, degrading $u$ and $hu$. Figure~\ref{fig:2ddam_cont} shows the continuation result, with thin, correctly placed fronts and an axis depth closer to the reference than at $\alpha = 10$.

\begin{figure}[H]
    \centering
    \includegraphics[width=0.9\linewidth]{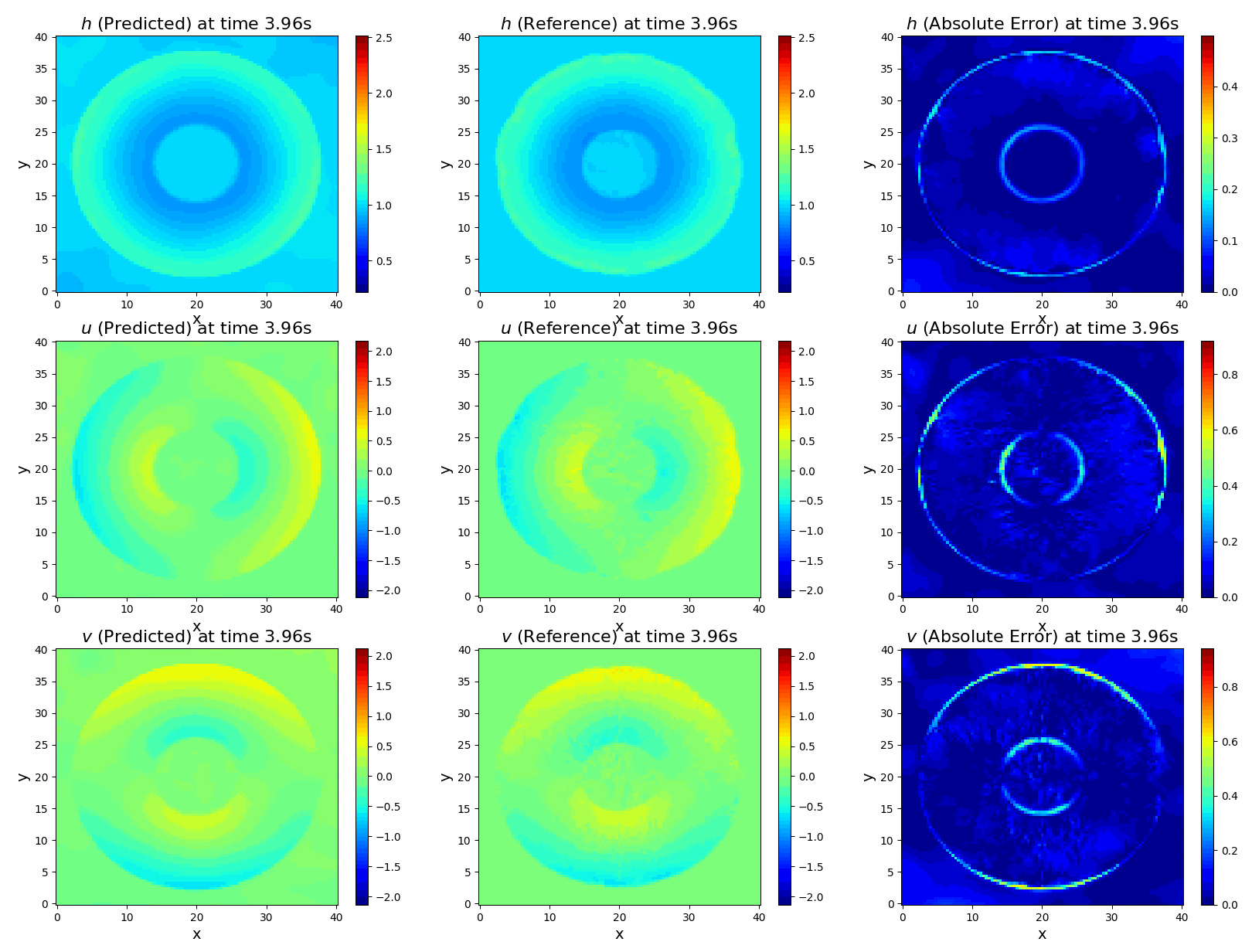}
    \caption{2D radial dam break, continuation: two-dimensional fields of the depth $h$ and the velocity components $u$ and $v$ at the final time $t = 3.96$~s, prediction (left), reference (center), and absolute error (right). The error is confined to thin circular bands on the outer bore and the inner rebound ring, while the rest of the domain is reproduced at noise level.}
    \label{fig:2ddam_field}
\end{figure}

Figure~\ref{fig:2ddam_field} shows the full 2D fields of the continuation at the final time: the error on $h$, $u$ and $v$ is confined to thin circular bands following the outer bore and the inner rebound ring, and the rest of the domain is at noise level.

As in 1D, the lowest continuation error is reached at a re-sweep (RMS/range$(u)$ from $0.89\%$ at sweep~0 to $0.73\%$ at sweep~1), and the error does not decrease monotonically across sweeps. Adding a fifth time window (nw5) does not fill the axis: the depth there stays close to $0.86$~m against $1.067$~m for the reference. The complete per-sweep metrics are given in \ref{app:2ddam_metrics}.

\section{Conclusion}
\label{sec:conclusion}

This study compared the conservative and non-conservative formulations of the shallow-water equations and evaluated the three training strategies proposed in this work: BGSS, the vanishing-viscosity curriculum and the compression-switched shock-capturing viscosity. On all three benchmarks, the trained PINNs reproduce the smooth regions of the flow at noise level, and the error is concentrated at the shock. Which strategy reduces this error depends on whether the shock forms during the simulation or is present from the initial time.

BGSS reduces the error that accumulates from one S2S time window to the next. As in the flow-over-a-hump, it is effective when this accumulation dominates, where shocks form progressively and the later time windows carry most of the error. On the 1D dam break, the shock is present at constant amplitude in every time window. The error then does not come mainly from accumulation, and BGSS leaves it nearly unchanged. The convergence of BGSS across sweeps is non-monotone, so the sweep must be selected rather than taken as the last one.

The vanishing-viscosity curriculum replaces the shock by a smooth layer whose width decreases during training, so that the network first learns an easy solution and then follows it toward the inviscid one. The viscosity floor reached at the end of training remains problem-dependent and is best set per time window when the time windows are not equally difficult. The gains of the vanishing-viscosity curriculum add to those of BGSS, and combining both with S2S reduces $L^2_u$ on the flow over a hump from 6.37\% for the mono-domain baseline to 2.68\%. On the 1D dam break, the final L-BFGS phase lowers the loss by smoothing the shock and increases the error, and was therefore disabled.

In full double precision, with the division by the depth confined to the flux and to the evaluation of the velocity, the conservative formulation can be trained on all three benchmarks and gives the lowest mass errors of the study ($\mathrm{MAPE}_{\mathrm{mass}} = 0.0077\%$ on the 1D dam break). It does not reduce the error at the shock by itself. A strong-form PINN minimizes the residual of the differential form and never discretizes the integral form from which the Rankine--Hugoniot conditions follow, so the conserved variables do not guarantee the correct shock speed as they do in a finite-volume scheme. The benefit of the conservative formulation at the shock depends on the artificial viscosity combined with it.

The compression-switched shock-capturing viscosity confines the dissipation to the regions where the flow compresses. With the non-conservative formulation, it does not lower $L^2_u$ on the 1D dam break. The depth-weighted shock-capturing viscosity, used with the conservative formulation, gives the lowest errors on this benchmark, and at the same network depth $L^2_u$ decreases from 8.33\% to 3.09\%. It is also the only combination of formulation and viscosity type without a reproducible instability over the tested network depths and collocation densities. On this benchmark, the error at a shock present from the initial time was therefore reduced reliably only by modifying the formulation and the viscosity together.

Extending to two dimensions requires tuning. On the 2D radial dam break, when the coefficient of the depth-weighted shock-capturing viscosity is held fixed, the error increases as the coefficient also increases; the run without artificial viscosity gives the lowest error among fixed coefficients. The depth-weighted shock-capturing viscosity improves on that run only with the shock-thickness continuation, which gives $L^2_h = 1.58\%$ against a fine axisymmetric finite-volume reference. The remaining error lies on the outer shock and at the axis rebound.

The sweeps reported for BGSS were selected using the reference solution, and a selection criterion that does not require the reference, based for instance on the residual, remains to be defined. All three benchmarks are forward problems, for which a finite-volume solver remains much cheaper. Therefore, the present results do not argue for PINNs in that setting; they reduce the shock error that parametric or inverse uses of PINNs would inherit, and shorter training remains a prerequisite for those uses. Furthermore, formulations that explicitly treat the shock, such as variational residuals~\cite{kharazmi_hp-vpinns_2021} or domain decompositions aligned with the shock~\cite{jagtap_conservative_2020}, could be combined with the conservative formulation and the depth-weighted shock-capturing viscosity to reduce the remaining errors at the shock.

\subsection*{\bf Acknowledgments}

This research was supported by the Natural Sciences and Engineering Research Council of Canada (Grant No. RGPIN-2021-02693 and RGPIN-2026-04429). The financial support is gratefully acknowledged.

\subsection*{\bf Code availability}
The software and data are available at \textit{github.com/ETS-GRANIT/SWE\_PINN}.

\subsection*{\bf Declarations of Competing Interest}
The authors declare that they have no known competing financial interests or personal relationships that could have appeared to influence the work reported in this paper.

\subsection*{\bf Contribution Statement}
Mehdi Yahiaoui and Mathieu Mullins contributed equally to this work and are co-first authors.
Mehdi Yahiaoui: Conceptualization, Methodology, Software, Validation, Visualization, Writing -- original draft, Writing -- review \& editing.
Mathieu Mullins: Conceptualization, Methodology, Software, Validation, Visualization, Writing -- original draft, Writing -- review \& editing.
Azzeddine Soulaïmani: Conceptualization, Methodology, Validation, Writing -- review \& editing, Funding acquisition, Supervision.

\bibliographystyle{elsarticle-num}
\bibliography{references.bib}

\appendix

\section{Hyperparameters}
\label{hyperparameters}
This appendix contains the hyperparameters used for training the models presented in the results section.

\begin{table}[H]
    \centering
    \Large
    \renewcommand{\arraystretch}{1}
    \setlength{\tabcolsep}{6pt}
    \resizebox{\textwidth}{!}{%
        \begin{tabular}{cccccccc}
        \hline
        \textbf{Category} & \textbf{Parameter} & 1D hump: Plain&1D hump: Improved& 1D dam: Plain&1D dam: Improved& 2D dam: Plain&2D dam: Improved\\
        \hline
        \multirow{6}{*}{\textbf{Architecture}} 
        & Architecture & MLP  &Modified MLP, PirateNet  & MLP  &Modified MLP, PirateNet  & MLP  &Modified MLP, PirateNet \\
        & Number of layers & 8 &8   & 8 &8   & 8 &8  \\
        & Layer size & 256  &256    & 256  &256   & 256  &256   \\
        & Activation & Gelu &Gelu   & Gelu &Gelu   & Gelu &Gelu  \\
        & RWF (\(\mu, \sigma_{RWF}\)) & -&(2.0, 0.1)   & -&(1.0, 0.1)& -&(1.0, 0.1)\\
        & Fourier feature scale & -&2.0 & -&1.0& -&1.0\\
        \hline
        \multirow{11}{*}{\textbf{Training}}
        & Optimizer & Adam  &Adam & Adam  &Adam  & Adam  &Adam\\
        & Training steps & 120k &120k & 100k&100k& 60k&60k\\
        & Batch size & 2048 & 2048  & 2048 & 2048 & 2048 & 2048\\
        & Learning rate & 0.001  &0.001    & 0.001  &0.001 & 0.001  &0.001\\
        & Decay (rate, steps) & (0.9, 2000) & (0.9, 2000) & (0.9, 2000) & (0.9, 2000) & (0.9, 2000) & (0.9, 2000) \\
        & Causal tolerance & - &1.0  & - &1.0 & - &1.0 \\
        & Causal splits & - &32  & - &32 & - &32 \\
        & Loss weights update & - &Grad norm  & - &Grad norm & - &Grad norm \\
        & Initial weights (\(\lambda_{ic}, \lambda_{bc}, \lambda_{r}\)) & (1, 1, 1)  &(1, 1, 1)  & (1, 1, 1)  &(1, 1, 1)  & (1, 1, 1)  &(1, 1, 1) \\
        & S2S windows & 1  &4  & 1  &4  & 1  &1\\
        & LAAF scale & -&2.0   & -&2.0 & -&-\\
        & Artificial viscosity & - & 0.0001  & - &0.0001  & -&0.0001 \\
        \hline
        \end{tabular}
    }
    \caption{Hyperparameters of the plain and improved PINNs for the three benchmarks (FP32 training with FP64 L-BFGS, \cite{mullins_benchmarking_2026}).}
    \label{tab:hp_hump}
\end{table}

\begin{table}[H]
    \centering
    \small
    \setlength{\tabcolsep}{6pt}
    \resizebox{\textwidth}{!}{%
    \begin{tabular}{l l c c c}
        \hline
        \textbf{Category} & \textbf{Parameter} & 1D hump: refined & 1D dam: refined & 2D dam: continuation \\
        \hline
        \multirow{3}{*}{\textbf{Precision}}
        & Global precision & FP64 & FP64 & FP64 \\
        & $\varepsilon_{\text{Adam}}$ & $10^{-6}$ & $10^{-6}$ & $10^{-6}$ \\
        & \texttt{rcond} (least squares, PI-init) & explicit $\varepsilon_{\text{FP32}}$ & explicit $\varepsilon_{\text{FP32}}$ & explicit $\varepsilon_{\text{FP32}}$ \\
        \hline
        \multirow{4}{*}{\textbf{Architecture}}
        & Architecture & PirateNet $8\times256$ & PirateNet $8\times256$ & PirateNet $1\times256$ \\
        & Activation & Gelu & Gelu & tanh \\
        & Fourier scale $\sigma_F$ & 1.2 & 1.0 & 2.0 \\
        & RWF $(\mu,\sigma_{RWF})$ & $(0.5, 0.1)$ & $(1.0, 0.1)$ & $(1.0, 0.1)$ \\
        \hline
        \multirow{5}{*}{\textbf{Training}}
        & Adam steps per window & 50k & 100k & 30k \\
        & Learning rate, decay & $10^{-3}$, $(0.9, 2000)$ & $10^{-3}$, $(0.9, 2000)$ & $10^{-3}$, $(0.9, 2000)$ \\
        & Batch size per device & 2048 & 2048 & 2048 \\
        & L-BFGS & enabled, 5k steps & disabled & disabled \\
        & L-BFGS batch size & $2304 = 48^2$ & --- & --- \\
        \hline
        \multirow{5}{*}{\textbf{S2S and sweeping}}
        & Number of windows $N_w$ & 5 & 4 & 4 \\
        & Window width $\Delta T$ & 0.2 s & 1.0 s & 1.0 s \\
        & Number of re-sweeps $M$ & 4 & 0 (one tested, not retained) & 2 \\
        & Budget divisor $d$ & 10 & 2 (tested re-sweep only) & 2 \\
        & Re-sweep schedule & learning rate $10^{-5}$, no warm-up & learning rate $10^{-5}$, no warm-up & learning rate $10^{-5}$, no warm-up \\
        \hline
        \multirow{4}{*}{\textbf{Viscosity curriculum}}
        & $\nu_{\text{start}}$ & $10^{-2}$ & $10^{-2}$ & --- \\
        & $\nu_{\text{end}}$ & $[10^{-5}\!\times\!4,\ 10^{-4}]$ (per window) & $10^{-4}$ (uniform) & --- \\
        & Hold fraction $\rho$ & 0.3 & 0.3 & --- \\
        & Applied to & momentum only & momentum only & --- \\
        \hline
        \multirow{4}{*}{\textbf{Shock-capturing viscosity}}
        & $\delta_{\max}$, $\delta_{\min}$ (dimensionless) & --- & --- & $0.19$, $0.02$ \\
        & Stage budgets (first window) & --- & --- & $1{:}1{:}1{:}2{:}4$ \\
        & Depth floor $h_{\mathrm{floor}}$ & --- & --- & $10^{-8}$ \\
        & Applied to & --- & --- & momentum (artificial pressure) \\
        \hline
    \end{tabular}%
    }
    \caption{Hyperparameters of the refined full double-precision configurations of Sections~\ref{sssec:fp64}--\ref{sssec:hump_summary} and~\ref{sssec:1ddam_refinement}--\ref{sssec:1ddam_plateau}, and of the 2D shock-thickness continuation of Section~\ref{sssec:2ddam_results}. The fixed-$\alpha$, nw5 and kp runs of the 2D study differ from the continuation only as described in \ref{app:2ddam_metrics}.}
    \label{tab:hp_refined}
\end{table}

\section{Additional shock-oriented metrics for the 1D dam-break robustness study}
\label{app:shock_metrics}
This appendix reports the full per-sweep results of the robustness study of Section~\ref{sssec:1ddam_robustness}: the relative $L^2$ error grids for the three formulation--viscosity combinations summarized there (Table~\ref{tab:1ddam_l2_sweep}), and the complete shock-oriented metric set (Eqs.~\eqref{eq:rms_range}--\eqref{eq:dtv}) for all four combinations.

Table~\ref{tab:1ddam_l2_sweep} gathers the complete-field relative $L^2$ errors of $u$, $h$ and $hu$ for three combinations: the vanishing-viscosity curriculum (VV, $\nu_{\text{start}} = 10^{-2} \to \nu_{\text{end}} = 10^{-4}$) with the non-conservative (NC) and conservative (C) formulations, and the shock-capturing viscosity (SCV, $\alpha = 0.8$) with the non-conservative formulation. Each configuration $L_iN_j$ pairs a network depth ($L_i$: $i$ PirateNet residual blocks) with a collocation density ($N_1$: 2048 collocation points per batch, $N_2$: 4096). Sweep~0 is the initial run and sweeps~1--2 are two re-sweeps; all runs use a single seed. The lowest errors (bold) are obtained by $L_1N_2$ with the conservative VV formulation.

\begin{table}[H]
    \centering
    \small
    \setlength{\tabcolsep}{4pt}
    \begin{tabular}{cc|ccc|ccc|ccc}
        \hline
         & & \multicolumn{3}{c|}{VV, NC} & \multicolumn{3}{c|}{SCV, NC} & \multicolumn{3}{c}{VV, C} \\
        \cline{3-11}
        Config. & Sweep & $L^2_u$ & $L^2_h$ & $L^2_{hu}$ & $L^2_u$ & $L^2_h$ & $L^2_{hu}$ & $L^2_u$ & $L^2_h$ & $L^2_{hu}$ \\
        \hline
        \multirow{3}{*}{$L_1N_1$} & 0 & 5.81  & 1.00 & 6.03  & 8.33  & 1.44  & 8.59  & 7.92 & 1.18 & 6.99 \\
         & 1 & 7.48  & 1.47 & 7.94  & 8.26  & 1.43  & 8.51  & 7.82 & 1.17 & 6.92 \\
         & 2 & 10.47 & 2.18 & 11.06 & 8.34  & 1.44  & 8.59  & 7.74 & 1.16 & 6.85 \\
        \hline
        \multirow{3}{*}{$L_1N_2$} & 0 & 9.68  & 1.64 & 10.15 & 46.80 & 8.83  & 49.91 & 4.89 & 0.85 & 4.93 \\
         & 1 & 9.59  & 1.62 & 10.00 & 66.13 & 13.07 & 76.43 & 4.76 & 0.83 & 4.81 \\
         & 2 & 9.67  & 1.62 & 10.05 & 67.24 & 13.13 & 76.72 & \textbf{4.76} & \textbf{0.81} & \textbf{4.67} \\
        \hline
        \multirow{3}{*}{$L_2N_1$} & 0 & 12.26 & 2.22 & 12.89 & 8.23  & 1.42  & 8.48  & 5.37 & 0.97 & 5.46 \\
         & 1 & 11.85 & 2.21 & 12.61 & 8.30  & 1.43  & 8.55  & 5.27 & 0.95 & 5.36 \\
         & 2 & 12.15 & 2.24 & 12.89 & 8.27  & 1.43  & 8.52  & 5.04 & 0.89 & 5.00 \\
        \hline
        \multirow{3}{*}{$L_2N_2$} & 0 & 11.25 & 1.84 & 11.28 & 8.89  & 1.51  & 8.97  & 67.38 & 11.58 & 66.95 \\
         & 1 & 11.29 & 1.81 & 11.41 & 8.76  & 1.48  & 8.84  & 66.55 & 11.46 & 66.63 \\
         & 2 & 11.86 & 1.94 & 12.01 & 8.78  & 1.49  & 8.86  & 65.76 & 11.34 & 66.19 \\
        \hline
        \multirow{3}{*}{$L_3N_1$} & 0 & 9.61  & 1.64 & 9.90  & 8.43  & 1.45  & 8.67  & 6.52 & 1.02 & 5.76 \\
         & 1 & 9.36  & 1.61 & 9.65  & 8.48  & 1.46  & 8.72  & 7.50 & 1.17 & 6.62 \\
         & 2 & 9.65  & 1.65 & 9.94  & 8.36  & 1.44  & 8.60  & 7.97 & 1.23 & 7.07 \\
        \hline
        \multirow{3}{*}{$L_3N_2$} & 0 & 7.46  & 1.25 & 7.73  & 8.81  & 1.49  & 8.89  & 7.04 & 1.04 & 6.20 \\
         & 1 & 7.96  & 1.34 & 7.87  & 8.67  & 1.47  & 8.75  & 7.36 & 1.09 & 6.49 \\
         & 2 & 7.57  & 1.26 & 7.50  & 8.68  & 1.47  & 8.76  & 7.49 & 1.11 & 6.63 \\
        \hline
    \end{tabular}
    \caption{Complete-field relative $L^2$ error (\%) per configuration and sweep. VV: vanishing-viscosity curriculum; SCV: shock-capturing viscosity; NC/C: non-conservative/conservative formulation.}
    \label{tab:1ddam_l2_sweep}
\end{table}

\begin{table}[H]
    \centering
    \small
    \setlength{\tabcolsep}{6pt}
    \resizebox{\textwidth}{!}{%
    \begin{tabular}{l c c c c c}
        \hline
        Configuration & $\mathrm{RMS/range}(u)$ (\%) & $\varepsilon_u^h$ (\%) & Front lag (\%) & $\Delta\mathrm{TV}/\mathrm{TV}$ $h$/$hu$/$u$ (\%) & $\mathrm{OS/range}$ $h$/$hu$/$u$ (\%) \\
        \hline
        $L_1N_1$ & 5.95 & 10.34 & 0.11 & 54.99/45.79/44.93 & 7.43/25.18/24.07 \\
        $L_1N_2$ & 5.49 & 9.59  & 0.34 & 22.63/21.52/22.59 & 2.84/9.03/13.51 \\
        $L_2N_1$ & 6.90 & 12.20 & 0.48 & 11.83/7.21/7.04   & 2.12/6.08/5.69 \\
        $L_2N_2$ & 6.74 & 11.81 & 0.40 & 29.79/29.15/28.26 & 2.27/15.06/11.10 \\
        $L_3N_1$ & 5.48 & 9.61  & 0.37 & 11.14/9.43/9.09   & 0.83/5.02/3.66 \\
        $L_3N_2$ & 4.30 & 7.21  & 0.12 & 25.68/22.88/25.63 & 2.03/7.41/9.48 \\
        \hline
    \end{tabular}
    }
    \caption{Vanishing-viscosity curriculum, non-conservative formulation: shock-oriented metrics (sweep~0) for the six configurations of Table~\ref{tab:1ddam_l2_sweep}.}
    \label{tab:1ddam_unif_nc_metrics}
\end{table}

\begin{table}[H]
    \centering
    \small
    \setlength{\tabcolsep}{6pt}
    \resizebox{\textwidth}{!}{%
    \begin{tabular}{l c c c c c}
        \hline
        Configuration & $\mathrm{RMS/range}(u)$ (\%) & $\varepsilon_u^h$ (\%) & Front lag (\%) & $\Delta\mathrm{TV}/\mathrm{TV}$ $h$/$hu$/$u$ (\%) & $\mathrm{OS/range}$ $h$/$hu$/$u$ (\%) \\
        \hline
        $L_1N_1$ & 4.74  & 8.31  & 0.303 & 5.59/4.83/4.34    & 1.53/3.17/2.10 \\
        $L_1N_2$ & 38.20 & 68.27 & 0.697 & 188.5/200.0/170.7 & 45.39/141.3/89.10 \\
        $L_2N_1$ & 4.70  & 8.23  & 0.305 & 2.31/1.57/1.39    & 0.203/1.03/0.569 \\
        $L_2N_2$ & 4.99  & 8.75  & 0.285 & 1.91/1.29/0.911   & 0.401/0.866/0.629 \\
        $L_3N_1$ & 4.75  & 8.32  & 0.307 & 3.51/2.52/2.50    & 0.526/1.26/0.820 \\
        $L_3N_2$ & 4.75  & 8.32  & 0.306 & 2.10/1.47/1.15    & 0.49/0.99/1.452 \\
        \hline
    \end{tabular}
    }
    \caption{Shock-capturing viscosity ($\alpha = 0.8$), non-conservative formulation: shock-oriented metrics (Eqs.~\eqref{eq:rms_range}--\eqref{eq:dtv}, complete field, sweep~0) for the six  configurations of Table~\ref{tab:1ddam_l2_sweep}.}
    \label{tab:1ddam_ln_metrics}
\end{table}

\begin{table}[H]
    \centering
    \small
    \setlength{\tabcolsep}{6pt}
    \resizebox{\textwidth}{!}{%
    \begin{tabular}{l c c c c c}
        \hline
        Configuration & $\mathrm{RMS/range}(u)$ (\%) & $\varepsilon_u^h$ (\%) & Front lag (\%) & $\Delta\mathrm{TV}/\mathrm{TV}$ $h$/$hu$/$u$ (\%) & $\mathrm{OS/range}$ $h$/$hu$/$u$ (\%) \\
        \hline
        $L_1N_1$ & 4.40 & 6.49 & 0.204 & 8.95/7.43/7.84 & 0.77/3.13/3.54 \\
        $L_1N_2$ & 2.70 & 4.31 & 0.014 & 12.19/9.22/9.04 & 1.88/5.04/5.04 \\
        $L_2N_1$ & 2.86 & 4.65 & 0.038 & 4.84/3.64/4.06 & 0.63/2.23/2.96 \\
        $L_2N_2$ & 37.37 & 65.63 & 30.67 & 3.08/73.68/82.44 & 3.81/0.02/0.01 \\
        $L_3N_1$ & 4.53 & 6.85 & 0.192 & 11.82/9.84/11.48 & 0.77/4.90/5.14 \\
        $L_3N_2$ & 4.26 & 6.27 & 0.202 & 6.58/5.67/6.71 & 0.49/2.66/3.00 \\
        \hline
    \end{tabular}
    }
    \caption{Vanishing-viscosity curriculum, conservative formulation: shock-oriented metrics (sweep~0) for the six configurations of Table~\ref{tab:1ddam_l2_sweep}. $L_2N_2$'s near-zero overshoot on $hu$ and $u$ alongside its extreme front lag indicates a misplaced front rather than an oscillatory divergence.}
    \label{tab:1ddam_unif_c_metrics}
\end{table}

\begin{table}[H]
    \centering
    \small
    \setlength{\tabcolsep}{6pt}
    \resizebox{\textwidth}{!}{%
    \begin{tabular}{l c c c c c}
        \hline
        Configuration & $\mathrm{RMS/range}(u)$ (\%) & $\varepsilon_u^h$ (\%) & Front lag (\%) & $\Delta\mathrm{TV}/\mathrm{TV}$ $h$/$hu$/$u$ (\%) & $\mathrm{OS/range}$ $h$/$hu$/$u$ (\%) \\
        \hline
        $L_1N_1$ & 2.637 & 4.588 & 0.128 & 12.75/11.08/13.03 & 1.883/4.001/4.938 \\
        $L_1N_2$ & 2.234 & 3.914 & 0.076 & 14.42/13.39/13.68 & 3.249/4.434/6.239 \\
        $L_2N_1$ & 1.722 & 2.653 & 0.012 & 2.924/2.798/2.983 & 0.552/2.168/2.453 \\
        $L_2N_2$ & 1.269 & 1.980 & 0.008 & 3.823/3.194/3.603 & 0.629/1.174/1.717 \\
        $L_3N_1$ & 3.468 & 6.040 & 0.166 & 18.88/16.35/18.15 & 2.888/7.003/6.225 \\
        $L_3N_2$ & 1.420 & 2.146 & 0.012 & 5.029/4.692/4.687 & 1.028/1.487/1.992 \\
        \hline
    \end{tabular}
    }
    \caption{Shock-capturing viscosity with the conservative formulation: shock-oriented metrics (sweep~0) for the six configurations of Table~\ref{tab:1ddam_cons_compvisc_sweep}. $L_3N_1$ carries the group's highest values throughout, consistent with its upward drift over the re-sweeps; $L_2N_1$ and $L_2N_2$ remain the sharpest and most stable configurations for every metric.}
    \label{tab:1ddam_cons_compvisc_metrics}
\end{table}

\section{Per-sweep metrics for the 2D radial dam-break study}
\label{app:2ddam_metrics}
This appendix reports the per-sweep metrics of the configurations of Section~\ref{sssec:2ddam_results}, measured against the axisymmetric reference of Section~\ref{sssec:2ddam_reference}. The configurations are: the shock-thickness continuation; the continuation with five S2S windows instead of four (nw5); the fixed coefficients $\alpha \in \{0, 2.5, 40\}$; and the baseline coefficient $\alpha = 10$ with five S2S windows (nw5) or with the velocity recovered from the conserved variables by the Kurganov--Petrova desingularization $u = 2h\,(hu)/\big(h^2 + \max(h^2,\varepsilon^2)\big)$ with $\varepsilon = 10^{-8}$, instead of $u = hu/\max(h, h_{\mathrm{floor}})$ (kp). For every configuration, sweep~0 is the S2S pass and sweeps~1--2 are re-sweeps. The velocity components carry similar errors by radial symmetry, so $v$ is omitted; $u$ is the $x$-component of the PINN velocity, compared with the projection of the reference radial velocity on $x$ (Section~\ref{sssec:2ddam_reference}). Table~\ref{tab:2ddam_metrics_err} collects the accuracy metrics and Table~\ref{tab:2ddam_metrics_osc} the oscillation and total-variation metrics. The overshoot ratio $\mathrm{OS/range}$ is measured per instant against the local reference range, so that it captures a local front overshoot rather than an excursion beyond the global amplitude of the reference; it grows with the coefficient because the strong dissipation damps the axis rebound.

\begin{table}[H]
    \centering
    \small
    \setlength{\tabcolsep}{6pt}
    \resizebox{\textwidth}{!}{%
    \begin{tabular}{l c c c c c c}
        \hline
        Configuration & sweep & $L^2_u$ (\%) & $L^2_h$ (\%) & $\mathrm{RMS/range}(u)$ (\%) & $\mathrm{RMS/range}(h)$ (\%) & $\varepsilon_u^h$ (\%) \\
        \hline
        Continuation & 0 & 20.47 & 1.93 & 0.89 & 0.83 & 19.02 \\
        Continuation & 1 & 16.86 & 1.58 & 0.73 & 0.68 & 15.63 \\
        Continuation & 2 & 17.04 & 1.61 & 0.74 & 0.69 & 15.81 \\
        \hline
        Continuation $+$ nw5 & 0 & 22.33 & 1.93 & 0.97 & 0.83 & 20.66 \\
        Continuation $+$ nw5 & 1 & 16.67 & 1.65 & 0.72 & 0.71 & 15.55 \\
        Continuation $+$ nw5 & 2 & 17.34 & 1.67 & 0.75 & 0.72 & 16.16 \\
        \hline
        $\alpha = 0$        & 0 & 21.11 & 1.86 & 0.92 & 0.80 & 19.69 \\
        $\alpha = 0$        & 1 & 18.70 & 2.01 & 0.81 & 0.86 & 17.10 \\
        $\alpha = 0$        & 2 & 18.27 & 2.00 & 0.79 & 0.86 & 16.70 \\
        \hline
        $\alpha = 2.5$      & 0 & 22.71 & 2.17 & 0.98 & 0.93 & 21.06 \\
        $\alpha = 2.5$      & 1 & 21.74 & 2.11 & 0.94 & 0.91 & 20.27 \\
        $\alpha = 2.5$      & 2 & 22.23 & 2.13 & 0.96 & 0.91 & 20.61 \\
        \hline
        nw5 ($\alpha = 10$) & 0 & 34.15 & 3.18 & 1.48 & 1.37 & 31.72 \\
        nw5 ($\alpha = 10$) & 1 & 28.62 & 2.79 & 1.24 & 1.20 & 26.59 \\
        nw5 ($\alpha = 10$) & 2 & 29.84 & 2.84 & 1.29 & 1.22 & 27.62 \\
        \hline
        kp ($\alpha = 10$)  & 0 & 32.26 & 2.85 & 1.40 & 1.22 & 29.79 \\
        kp ($\alpha = 10$)  & 1 & 32.22 & 2.97 & 1.40 & 1.27 & 29.96 \\
        kp ($\alpha = 10$)  & 2 & 31.24 & 2.90 & 1.35 & 1.24 & 28.97 \\
        \hline
        $\alpha = 40$       & 0 & 39.47 & 3.76 & 1.71 & 1.61 & 36.82 \\
        $\alpha = 40$       & 1 & 38.28 & 3.90 & 1.66 & 1.67 & 35.56 \\
        $\alpha = 40$       & 2 & 39.37 & 4.03 & 1.71 & 1.73 & 36.62 \\
        \hline
    \end{tabular}
    }
    \caption{2D radial dam break: accuracy metrics per sweep, with radial reference, relative $L^2$, range-normalized error, and depth-weighted velocity error $\varepsilon_u^h$. The continuation reaches the lowest error at its best sweep; the error increases monotonically with the viscosity coefficient.}
    \label{tab:2ddam_metrics_err}
\end{table}

\begin{table}[H]
    \centering
    \small
    \setlength{\tabcolsep}{6pt}
    \resizebox{\textwidth}{!}{%
    \begin{tabular}{l c c c c c}
        \hline
        Configuration & sweep & $\mathrm{OS/range}(u)$ (\%) & $\mathrm{OS/range}(h)$ (\%) & $\Delta\mathrm{TV/TV}(u)$ (\%) & $\Delta\mathrm{TV/TV}(h)$ (\%) \\
        \hline
        Continuation & 0 & 5.00 & 5.24 & 1.19 & 0.03 \\
        Continuation & 1 & 4.03 & 9.23 & 3.90 & 4.12 \\
        Continuation & 2 & 3.34 & 10.08 & 4.24 & 3.70 \\
        \hline
        Continuation $+$ nw5 & 0 & 7.77 & 9.26 & 3.79 & 2.94 \\
        Continuation $+$ nw5 & 1 & 3.39 & 9.26 & 4.52 & 4.18 \\
        Continuation $+$ nw5 & 2 & 3.65 & 10.23 & 4.82 & 3.87 \\
        \hline
        $\alpha = 0$        & 0 & 3.45 & 3.44 & 0.85 & 2.44 \\
        $\alpha = 0$        & 1 & 4.46 & 10.41 & 4.95 & 7.06 \\
        $\alpha = 0$        & 2 & 3.54 & 7.97 & 3.79 & 5.70 \\
        \hline
        $\alpha = 2.5$      & 0 & 5.54 & 14.68 & 1.51 & 0.91 \\
        $\alpha = 2.5$      & 1 & 3.77 & 18.55 & 0.72 & 0.32 \\
        $\alpha = 2.5$      & 2 & 3.86 & 18.21 & 1.37 & 0.76 \\
        \hline
        nw5 ($\alpha = 10$) & 0 & 2.28 & 14.49 & 6.19 & 10.25 \\
        nw5 ($\alpha = 10$) & 1 & 3.37 & 18.86 & 2.95 & 3.76 \\
        nw5 ($\alpha = 10$) & 2 & 2.68 & 20.45 & 1.41 & 2.85 \\
        \hline
        kp ($\alpha = 10$)  & 0 & 0.79 & 15.48 & 5.54 & 8.21 \\
        kp ($\alpha = 10$)  & 1 & 3.44 & 28.59 & 1.28 & 4.06 \\
        kp ($\alpha = 10$)  & 2 & 3.94 & 27.12 & 0.93 & 3.34 \\
        \hline
        $\alpha = 40$       & 0 & 0.51 & 26.82 & 7.91 & 14.47 \\
        $\alpha = 40$       & 1 & 10.57 & 49.97 & 2.69 & 9.13 \\
        $\alpha = 40$       & 2 & 11.91 & 55.18 & 0.70 & 8.30 \\
        \hline
    \end{tabular}
    }
    \caption{2D radial dam break: oscillation and total-variation metrics per sweep, radial reference. $\mathrm{OS/range}(h)$ grows with the viscosity coefficient, from $\sim 8\%$ at $\alpha = 0$ to $55\%$ at $\alpha = 40$: the strong dissipation damps the axis rebound, so the network undershoots the local reference there. $\Delta\mathrm{TV}$ is higher at low viscosity.}
    \label{tab:2ddam_metrics_osc}
\end{table}

\end{document}